\documentclass[final]{siamltex}

\usepackage{amssymb,latexsym,amsmath}
\usepackage{epsfig}

 \usepackage{epsfig}

\usepackage{makeidx}
\usepackage{todonotes}

\allowdisplaybreaks

 \usepackage{graphicx,fancybox,latexsym,epsfig}
\usepackage{fancyhdr,amsmath,times,amsxtra,amssymb}
\usepackage{color}

\def\eps{\epsilon}

\def\B{{\mathcal B}}

\def\F{{\mathcal F}}

\def\P{{\mathcal P}}

\def\T{{\mathcal T}}

\usepackage{amsmath}
\usepackage{amsfonts}
\usepackage{array}
\usepackage{dsfont}
\usepackage{amssymb}
\usepackage{bbold}
\usepackage{caption}
\usepackage{standalone}
\usepackage{accents}
\usepackage{enumitem}
\usepackage{tikz}
\usetikzlibrary{arrows.meta, calc}
\usepackage{pgfplots}
\pgfplotsset{compat=1.6}
\usepgfplotslibrary{groupplots}
\usepackage{cancel}
\allowdisplaybreaks

\newtheorem{assumption}[theorem]{Assumption}
  \newtheorem{remark}[theorem]{Remark}
  \newtheorem{example}[theorem]{Example}

\usepackage{amssymb,latexsym,amsmath}
\usepackage{mathrsfs}
\usepackage{epsfig}
\usepackage{caption}
\usepackage{hyperref}

\newcommand{\R}{\mathds{R}}
\newcommand{\Zplus}{\mathds{Z}_+}
\newcommand{\N}{\mathds{N}}

\def\qed{\hfill $\diamond$}

\pgfplotsset{soldot/.style={color=blue,only marks,mark=*}}
\pgfplotsset{holdot/.style={color=blue,fill=white,only marks,mark=*}}
\fussy

\allowdisplaybreaks

\begin{document}
\sloppy
\title{On the Relation between two Robustness Formulations: Robustness in Stability to Perturbations (RSP) and Distributionally Robust Optimization (DRO) \thanks{
This research was initiated during an Isaac Newton Institute Workshop. The author(s) would like to thank the Isaac Newton Institute for Mathematical Sciences, Cambridge, for support and hospitality during the programme [\#34;Bridging Stochastic Control And Reinforcement Learning: Theories and Applications] where work on this paper was initiated. This work was supported by EPSRC grant no EP/R014604/1.\#34 and the Natural Sciences and Engineering Research Council (NSERC) of Canada}
}

\author{Joffre Decore, Jan Ob{\L}\'oj and Serdar Y\"uksel
\thanks{Joffre Decore and Serdar Y\"uksel are with the Department of Mathematics and Statistics, Queen's University, Kingston, ON, Canada, emails: \{joffre.decore@queensu.ca,yuksel\}@queensu.ca. Jan Ob{\L}\'oj is with the Mathematical Institute, Oxford University, UK, email: \{jan.obloj@maths.ox.ac.uk.}
 }

\maketitle

\begin{abstract}
In Bayesian decision, stochastic optimization and stochastic control applications, typically the decision/control design is based on a given idealised probabilistic model, raising the problem of performance loss due to the mismatch between the assumed model and the actual model. Among  robustness formulations introduced to study the effects of the mismatch, two are particularly common: (a) Distributionally Robust Optimization (DRO) framework postulates a minimax decision optimizer which considers models in a neighborhood of the nominal one, and (b) Robustness in Stability to Perturbations (RSP), a term introduced in this paper, refers to a paradigm which is more common than DRO, under which the loss due to applying, under the true model, the design derived based on an incorrect model, decays to zero as the incorrect model approaches the true model. We establish the following: (i) Asymptotic DRO and RSP are generally not comparable as they do not imply one other. This is established via two counterexamples, both for static and dynamic problems. (ii) Asymptotic DRO generally implies value convergence. (iii) Conditions which allow for the exchange of min and max in the DRO formulation via Sion's minimax theorem imply that DRO is equivalent to value convergence. However, for many applications, including single-stage empirical Bayesian decision problems and continuous-convergence of kernels, value congergence and RSP are known to be simultaneously satisfied, and accordingly DRO does imply RSP for such practical applications. (iv) As a by-product of our analysis, for the dynamic programming recursions under the DRO formulation, we develop several regularity properties facilitating dynamic programming, measurable selection and the applicability of Sion's minimax theorem. During our analysis, we also re-interpret several results in the literature and show their equivalence with RSP.
 \end{abstract}


\section{Introduction: Robustness of the Design with respect to Model Misspecification}\label{section:intro}

Robustness is a fundamental consideration in applied mathematics, engineering, finance and sciences at large: Scientific reasoning based on modeling would not be as successful if our approach, interpretations or designs were not robust to small mistakes or simplifications in our modeling. In particular, in Bayesian decision, stochastic optimization and stochastic control applications, typically the analysis is performed assuming a given model, an often idealised probabilistic description of the reality, holds. The decision/control design is based on that given model, raising the problem of performance loss due to the mismatch between the assumed model and the actual model, the truthful description of reality.

Two popular paradigms have emerged for studying robustness. One is with regard to stability of control policy performance to small perturbations (which we will refer to as Robustness in Stability to Perturbations (RSP) in this paper), and the other is the Distributionally Robust Optimization Paradigm (to be denoted as DRO). In this paper, we present a comparative analysis between these two paradigms.  

\noindent{\bf DRO Paradigm.} Under the distributionally robust optimization (DRO) framework, it is assumed that the underlying probability measure of the system lies within an ambiguity set and a worst case single-stage optimization is made considering the probability measures in the ambiguity set. 
There have been many different interpretations and constructions of the ambiguity sets. The ambiguity can be on priors, on conditional transition kernels which may depend on the entire history, the current state, or the current time; or the ambiguity may only be with respect to the driving noise. The recent studies \cite{li2025rectangularity,blanchet2025distributionally,bauerle2022distributionally} provide different perspectives on the mathematical formulation, beyond the particular topologies on ambiguity sets which also have had various flavours: To construct ambiguity sets, \cite{blanchet2019quantifying,esfahani2015,bartlSensitivityAnalysisWasserstein2021,bartlneufeld2023sensitivity,wang2026lipschitz} use the Wasserstein metric, \cite{erdogan2005} uses the Prokhorov metric which metrizes the weak topology, \cite{tzortzis2015dynamic} has studied a min-max formulation where the one-stage transition kernel belongs to a ball under the total variation metric for each state action pair (see also 
\cite{sun2015} which uses the total variation metric under a different formulation), and \cite{nilim2005robust,iyengar2005robust,lam2016} work with relative entropy. \cite{Rustem2012,iyengar2005robust,nilim2005robust} have studied robust dynamic programming approaches through a min-max formulation for fully observed finite state-action space models with uncertain transition probabilities. 

Closely related to the DRO approach in its essence, and equivalent to it when the balls are characterized by relative entropy between measures, a further common approach in the literature has been to consider risk sensitive formalism: The connections of this formulation to risk sensitive control were established in \cite{jacobson1973optimal,dupuis2000robust}. In this context, relative entropy constraints have been used in the literature to probabilistically model the uncertainty class, see e.g. \cite[Eqn. (4)]{dai1996connections} or \cite[Eqns. (2)-(3)]{dupuis2000robust}. Here, one selects a nominal system which satisfies a relative entropy bound between the actual measure and the nominal measure, solves a risk sensitive optimal control problem under the nominal model, and this solution value provides an upper bound for the original system performance over the entire uncertainty class. As such, a common approach in robust stochastic control has been to consider all models which satisfy certain bounds in terms of relative entropy pseudo-distance (or Kullback-Leibler divergence); see e.g. \cite{dupuis2000robust,dai1996connections,dupuis2000kernel,boel2002robustness} among others. %

Instead of a stochastic formulation, design of controllers that perform sufficiently well for all possible systems within deterministic and structured constraints, such as $H_\infty$ norm bounded perturbations, has been studied extensively in classical control theory \cite{basbern,bacsar2021robust,zhou1996robust}. Further related work with model uncertainty includes \cite{oksendal2014forward, benavoli2011robust,xu_mannor}, with some further work in the economics literature \cite{hansen2001robust, gossner2008entropy}. 


In summary, under the DRO paradigm, the design builds on a game theoretic formulation where the minimizer is the decision maker/optimizer/controller and the maximizer is the uncertainty.


\noindent{\bf RSP Paradigm via Continuous Convergence of Kernels and Adapted Topologies.} In another prominent and perhaps more commonly occurring paradigm, one designs a policy for an approximate model and applies the policy to a true system: The mismatch loss which arises due to the application of the design for the incorrect model but applied to the true model is to be small as the models approach one another. A precise definition will be given later in the paper. 

Under continuous convergence of kernels, \cite{kara2020robustness} in discrete-time and \cite{pradhan2022near} in continuous-time for controlled diffusion problems established robustness in the sense of RSP. Closely related to such results and continuous convergence, a topology on spaces of probability measures corresponding to laws of stochastic processes, which has been used in a wide variety of contexts in stochastic analysis, is defined by the following. A sequence of stochastic processes is said to converge to another process if their finite-dimensional marginals converge weakly, and their conditional distributions of future variables given the past (viewed as measure-valued stochastic processes) also converge weakly. Aldous has termed this {\it extended weak convergence} \cite{aldous1981weak} and Hellwig has named it {\it the information topology} \cite{hellwig1996sequential}; these have recently been shown to be equivalent in discrete-time \cite{backhoff2019all,pammer2024note}. The {\it adapted Wasserstein metric} \cite{bartl2024wasserstein,backhoff2019all,beiglbock2022approximation} has been shown to possess strong robustness properties in a variety of applications \cite{bayraktar2020continuity,julio2020adapted,bartl2023sensitivity}, not unlike the continuous weak convergence notion noted above, under which robustness in the sense of RSP is established (see \cite{saldi2025kernel} for a comprehensive review). 

Accordingly, DRO formulations using adapted Wasserstein distances have been considered going back at least to \cite{analui2014distributionally}. Its sensitivity analysis was studied by \cite{bartl2023sensitivity,jiang2024sensitivity} and duality obtained in \cite{jiang2026duality} which also highlighted why such formulations are not amenable to approaches via dynamic programming principles. This motivated directly alternative, related, formulations such as \cite{mirmominov2024dynamic,gao2024data}.
 
 We also note that approximation methods for stochastic control problems with standard Borel spaces through quantization, which lead to finite models, can be viewed as approximations of transition kernels, but this interpretation requires caution: indeed, \cite{SaYuLi17, arruda2012, arruda2013}, among many others, study approximation methods for Markov decision processes (MDPs)  where the convergence of approximate models is satisfied in a particularly constructed fashion. In particular, \cite{SaYuLi17} presents a construction for the approximate models through quantizing the actual model with continuous spaces (leading to a finite space model), which allows for continuity and robustness results with only a weak continuity assumption on the true transition kernel which, in turn, leads to {\it continuous weak convergence} of approximate models as discussed in \cite{KaraYuksel2021Chapter} and thus becomes an important special case of robustness in the sense of RSP. A detailed analysis of approximation methods for continuous state and action spaces can be found in \cite{SLYbook} for both fully observed and partially observed models. Under more stringent conditoins on the regularity properties, modulus of continuity under suitable kernel topologies have also been obtained: \cite{bozkurt2025model,zhou2024robustness,saldi2025kernel}.

\noindent{\bf Value Convergence and Continuity of Optimal Cost in Models.} An intermediary concept of robustness, at times studied as a separate criterion in the literature, is the continuous dependence of optimal cost in models, without robustness taken into the account. For fully observed models, \cite[Theorem 5.1]{Langen81} establishes continuity results for approximate models and gives a set convergence result for sets of optimal control actions, but this set convergence result is inconclusive for robustness without further assumptions on the true system model.  \cite{muller1997does} is another related work which studies continuity of the value function for fully observed models under a general metric defined as the integral probability metric, which captures both the total variation metric or the Kantorovich metric with different setups (which is not weaker than the metrics leading to weak convergence). Related upper semi-continuity and lower semi-continuity results have been obtained in convergence for measurement kernels in \cite{YukselOptimizationofChannels}. 

\noindent{\bf Robustness to Priors.} While in the above, we primarily focused on robustness due to modeling errors in system dynamics, in many applications the uncertainty is with regard to the prior probability models. Related work also includes recent studies \cite{YukselOptimizationofChannels,Prior2017}. \cite{YukselOptimizationofChannels} considers various topologies on the sets of observation channels in partially observed stochastic control and provides some supporting results. \cite{WuVerdu} and \cite{KYSICONPrior} present  robustness and continuity properties with respect to prior measures.

\subsection{Contributions}

\begin{itemize}
\item[(i)] Asymptotic DRO and RSP are generally not comparable as they do not imply one another. This is established via two counterexamples both for single-stage and multi-stage dynamic problems: Theorem \ref{SingleNotEquiv} shows the lack of implication relationship in the single-stage setup, while Theorem \ref{DynamicNotEquiv} establishes the result for the dynamic problem. We note that the result on DRO not implying RSP may be viewed as a surprising one. 
\item[(ii)] DRO does not generally imply value convergence, but Lemma \ref{DROimpliesuppercontinuity} shows that DRO does imply upper semicontinuity of the optimal value at the nominal model. Accordingly, when the optimal value is also lower semicontinuous, DRO implies value convergence, as established in Theorem \ref{DROimpliesvalue}.
\item[(iii)] We identify conditions for which DRO and RSP can be related through value convergence in single-stage Bayesian decision problems. In particular, under suitable continuity conditions, DRO implies RSP, and when the hypotheses of Sion's minimax theorem hold, DRO and RSP are equivalent. This is shown in Theorem \ref{thm:DRO_RSP_equivalence}. Furthermore, we provide sufficient conditions for which DRO, value convergence, and RSP hold simultaneously for standard empirical Bayesian decision problems.
\item[(iv)] We extend our comparison of DRO and RSP to infinite-horizon discounted cost dynamic control problems. For appropriately constructed ambiguity classes, we formulate the DRO problem through state-wise dynamic programming recursions and identify when they are well-defined. Under weak convergence, Proposition \ref{prop:weakDPwelldefined} shows that the iterations converge to a fixed point and Theorem \ref{thm:weakDROsolution} shows that this fixed point characterizes the DRO value. Furthermore, Theorem \ref{thm:weakDROconvergence} shows that the DRO value converges to the nominal optimal value as the ambiguity sets shrink. 

\item[(v)] As a by-product of our analysis, for the dynamic programming recursions under the DRO formulation, we identify conditions with which the minimax theorem is applicable and develop several regularity properties. These, under both weak and total variation convergence topologies, lead to measurable selection and associated existence and well-posedness results for dynamic programming. These are, to the best of our knowledge, new contributions to the DRO literature.
\end{itemize}

\begin{figure}[h]
    \centering
\begin{tikzpicture}[node distance=1.8cm, every node/.style={align=center}] 

    \node[draw, rectangle, minimum width=3.8cm, minimum height=1cm] (dro) {DRO robustness}; 
    \node[draw, rectangle, minimum width=3.8cm, minimum height=1cm, below of=dro] (val) {Value convergence}; 
    \node[draw, rectangle, minimum width=3.8cm, minimum height=1cm, below of=val] (rsp) {RSP robustness}; 
      
    \draw[-{Implies[length=5pt, width=6pt]}, double, double distance=1.5pt] 
        ([xshift=9pt]dro.south) -- node[right=2pt] {(c)} 
        ([xshift=9pt]val.north); 
        
    \draw[-{Implies[length=5pt, width=6pt]}, double, double distance=1.5pt] 
        ([xshift=9pt]val.south) -- node[right=2pt] {(d)} 
        ([xshift=9pt]rsp.north); 
        
    \draw[-{Implies[length=5pt, width=6pt]}, double, double distance=1.5pt] 
        ([xshift=-9pt]rsp.north) -- node[left=2pt] {(e)} 
        ([xshift=-9pt]val.south); 
        
    \draw[-{Implies[length=5pt, width=6pt]}, double, double distance=1.5pt] 
        ([xshift=-9pt]val.north) -- node[left=2pt] {(f)} 
        ([xshift=-9pt]dro.south);

    \draw[-{Implies[length=5pt, width=6pt]}, double, double distance=1.5pt]
        (dro.east)
        .. controls +(2.0cm,0) and +(2.0cm,0) ..
        coordinate[pos=0.5] (noimpDR)
        node[right=6pt, pos=0.5] {(b)}
        (rsp.east);
    
    \draw[line width=1.2pt]
        ($(noimpDR)+(-5pt,-6pt)$) -- ($(noimpDR)+(5pt,6pt)$);

    \draw[-{Implies[length=5pt, width=6pt]}, double, double distance=1.5pt]
        (rsp.west)
        .. controls +(-2.0cm,0) and +(-2.0cm,0) ..
        coordinate[pos=0.5] (noimpRD)
        node[left=6pt, pos=0.5] {(a)}
        (dro.west);
    
    \draw[line width=1.2pt]
        ($(noimpRD)+(-5pt,-6pt)$) -- ($(noimpRD)+(5pt,6pt)$);
\end{tikzpicture}
\caption{Implication relationships among the robustness formulations studied in this paper. (a) in general, we have that RSP robustness does not imply DRO robustness. (b) in general, we have that DRO robustness does not imply RSP robustness. (c) If $J^*(\cdot,Q)$ is lower semicontinuous at $P$, then DRO implies value convergence, see Corollary \ref{DROimpliesvalue}. The two are equivalent if minmax theorem holds giving (c)--(f), see Proposition \ref{prop:DRO=ValCnv}. 
(d)--(e) If $|J(P_n,Q,\gamma_{P_n}^*)-J(P,Q,\gamma_{P_n}^*)|\to0$ for every $P_n\to P$ weakly, then DRO implies RSP and under min-max theorem, the reverse is also true, see Theorem \ref{thm:DRO_RSP_equivalence}. Under suitable regularity of the inputs, $c, Q, \mathbb{U}$, all notions hold as summarised in Theorem \ref{thm:suffEquiv}. (c)--(f) highlight the implication relationships for the static single-stage setup which lead to similar arguments in the dynamic case; see Proposition \ref{prop:dynamicDROimpliesvalue} and Theorem \ref{thm:dynamicDRO_RSP_equivalence}.
\label{fig:relationsdiag}
}
\end{figure}
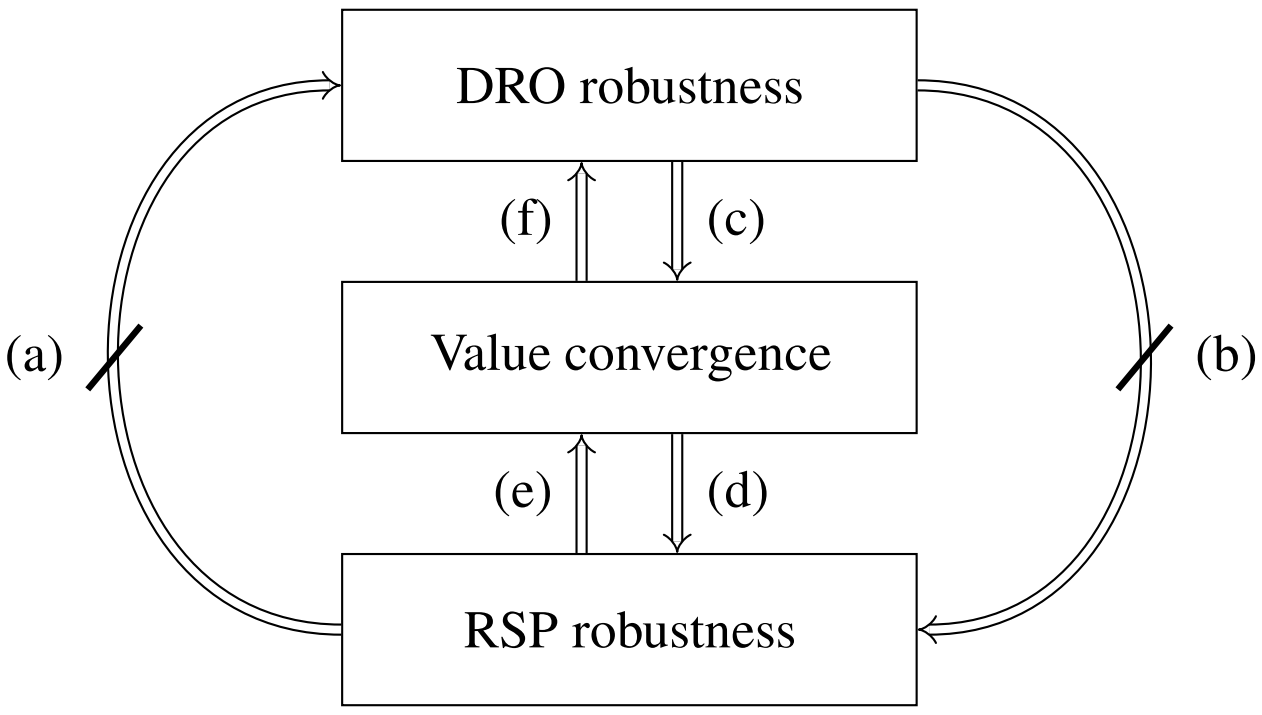

Our primary focus will be on multi-stage dynamic problems, however, due to its instructional value in view of relative simplicity and broad applicability, we will start our analysis with an application on robustness (including empirical consistency) of Bayesian decision problems. 

\section{Static (Single-Stage) Setup: On Robustness and Asymptotic Consistency of Bayesian Decision Making under RSP and DRO Formulations}

\begin{figure}[h]
\centering
\includegraphics[width=7cm,height=1.25cm]{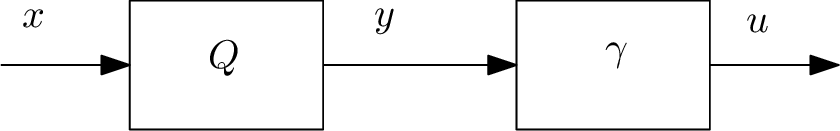}
\caption{Bayesian Decision Problem Setup}\label{InfoStChannelMeasurement}
\end{figure}

Let $\mathbb{X}$ be a state space. Let a nominal prior measure be denoted by  $P\in\mathcal{P}(\mathbb{X})$, where $\P(\mathbb{X})$ is the set of probability measures on $\mathbb{X}$, a measurement kernel/channel be given with $Q\in\mathcal{Q}$ and the decision/control action be selected under an admissible control policy from the set of such policies $\Gamma$: Here, $\Gamma$ is the set of Borel measurable functions from $\mathbb{Y}$ to $\mathbb{U}$, where $\mathbb{Y}$ and $\mathbb{U}$ are measurement and action spaces respectively. The optimal expected cost is defined as,
 \begin{align*}
    J^*(P,Q)&=\inf_{\gamma\in\Gamma} J(P, Q, \gamma),\quad \text{where }J(P,Q,\gamma) = 
    \int_{\mathbb{X}\times\mathbb{Y}} c(x,\gamma(y))Q(dy|x)P(dx),
  \end{align*}
see Figure \ref{InfoStChannelMeasurement} for an illustration. In our analysis, $Q$ will be fixed and we will be focusing on the dependence on $P$ and $\gamma$. We will hence write $J^*(P)$ or $J(P,\gamma) = 
E_{P}[ c(X,\gamma(Y))]$ etc. 
Specifically, we will consider sequences of $P_n\to P$, in some topology. This may be weak convergence, but we do not aim to restrict the notion of convergence $P_n \to P$ to be necessarily induced by a metric, e.g., setwise convergence may also be considered. We will also consider uncertainty neighbourhoods 
\[
\mathcal B_{r}^\rho(P) := \{\bar P \in \mathcal P(\mathbb X) : \rho(\bar P, P) \le r \},
\]
where $P \in \mathcal P(\mathbb X)$, $r>0$, and $\rho$ is a metric on ${\cal P}(\mathbb{X})$. We denote $C_b(\mathbb{X})$ the continuous and bounded functions of $\mathbb{X}$, and $B_b(\mathbb{X})$ the measurable and bounded functions of $\mathbb{X}$. 
Throughout this section, we will impose the following Standing Assumption:
\begin{assumption}\label{ass:standing_static}
The measurable cost function satisfies $c: \mathbb{X} \times \mathbb{U} \to \mathbb{R}_+$, and for every $x \in \mathbb{X}$, $c(x,\cdot) : \mathbb{U} \to \mathbb{R}_+$ is continuous. Furthermore $\mathbb{U}$ is compact.
\end{assumption}

Note that if $c(x,\cdot) : \mathbb{U} \to \mathbb{R}$ is continuous, by a standard measurable selection criterion (see Appendix~D of \cite{HernandezLermaMCP} or \cite{YukselOptimizationofChannels}), an optimal decision, which we denote $\gamma^*_{P}$, exists for any given prior $P\in \mathcal P(\mathbb X)$. We define now two notions of robustness that are the objects of our study in this paper. 

\begin{definition}[RSP]
Let $P_n \to P$. 
The Bayesian decision problem above is \emph{robust in the sense of Stability to Perturbations (RSP)} (with the topology noted) if
\begin{align}\label{RSPDef}
\bigg| E_{P}[ c(X,\gamma_{P_n}^*(Y))]  - E_{P}[ c(X,\gamma_P^*(Y))] \bigg|  \to 0 .
 \end{align}
\end{definition}
In applications typically the topology will be induced by a metric, in which case the above definition can be refined as {\it Robust in the sense of Stability to Perturbations (RSP) under $\rho$}. 

\begin{definition}[DRO]
We will say that the Bayesian decision problem above is asymptotically \emph{robust in the sense of Distributionally Robust Optimization (DRO) under $\rho$} if
\begin{align}\label{DRODef}
\lim_{ r \to 0}  \bigg| \inf_{\gamma \in \Gamma} \sup_{\bar{P} \in \mathcal{B}_{r}^\rho(P)}   E_{{\bar P}}[ c(X,\gamma(Y))] -  E_{P}[ c(X,\gamma_P^*(Y))]  \bigg| = 0.
\end{align}
\end{definition}
We often simplify the above and say that \emph{asymptotic DRO holds.} We note that both RSP and DRO are taken at the fixed $P$, although we will typically not make any assumptions about $P$, so if these robustness conditions hold at $P$, they would also hold at any other $P' \in \mathcal P(\mathbb X)$.

For completness, we also introduce a name for continuity of the value function.
\begin{definition} We say that \emph{value convergence} holds, if $J^*(\cdot, Q)$ is continuous at $P$, i.e., for any $P_n \to P$
    \begin{equation}
        \label{eq:VcnvDef}
        E_{P}[ c(X,\gamma_P^*(Y))] - E_{P_n}[ c(X,\gamma_{P_n}^*(Y))] = J^*(P,Q)-J^*(P_n,Q) \to 0.
    \end{equation}
\end{definition}

\noindent{\bf An Application and on the Notions of Convergence.} A typical application for the above problem is for the case where a prior measure is learned from $i.i.d.$ data. 
Let a random variable be repeatedly observed, but its probability measure not be known apriori. Let $\{(X_i),\,  i
\in \N \}$ be a sequence of $\mathbb{X}$-valued i.i.d. random variables generated according to some distribution $\mu$.  We encode this sequence by defining their empirical occupation measures
\[
\hat\mu_n(B)=
\frac{1}{n}\sum_{i=1}^{n} 1_{\{X_i \in B\}},\quad B \in\mathcal{B}(\mathbb{X}), n \in\mathbb{N}.  
\]
The strong law of large numbers instantly gives $\hat \mu_n(B) \to \mu(B)$ almost surely. As the above also applies for countable collections of test functions of the form $f(X_i)$, and such a collection can be used to  determine weak convergence \cite[Theorem 3.4.5]{ethier2009markov}, it follows that $\hat \mu_n \to \mu$ weakly with probability one (\cite{Dudley02}, Theorem 11.4.1). However, $\hat \mu_n$ cannot converge to $\mu$ in total variation or setwise, in general. On the other hand, if we know that $\mu$ admits a density, we can find estimators to estimate $\mu$ under total variation \cite[Chapter 3]{Devroye85}. More generally, the convergence holds in Wasserstein distances, under suitable additional conditions on the moments \cite{weed2017sharp,2092dbea-e841-3d2d-8fc6-3f70852182f4,fournier2013rate}. In the learning theoretic context, the convergence of optimal costs under $\hat \mu_n$ to the cost optimal for $\mu$ is called the {\it consistency of empirical risk minimization} (see \cite{Vap00} for an
overview). These convergence results highlight why weak convergence inducing metrics, including Wasserstein metrics in partcular, are operationally significant metrics on probability measures and transition kernels both for (\ref{RSPDef}) and (\ref{DRODef})


\subsection{Counterexamples to Equivalence} \label{sec:static_examples}
In general, neither of the two robustness frameworks implies the other. We state this explicitly and prove by building two explicit counterexamples.
\begin{proposition} \label{SingleNotEquiv}In the above setting, in general,
\begin{itemize}
    \item[(i)] Robustness in the sense of RSP (\ref{RSPDef}) does not imply robustness in the sense of DRO (\ref{DRODef}), and
    \item[(ii)] Robustness in the sense of DRO (\ref{DRODef}) does not imply robustness in the sense of RSP (\ref{RSPDef}).
\end{itemize}
\end{proposition}
\begin{remark} The above result may seems surprising at first as one could expect the DRO to be a strictly more conservative notion than RSP due to its formulation. However, DRO concerns policies which solve the minimax problem over an ambiguity set around $P$. This may both allow for a more restrictive class of policies and a larger set of test measures, while RSP concerns policies which are optimal for the individual perturbed priors $P_n$ thus leading to a more general class of policies but considered over a specific sequence of test measures. The two notions are, in general, different.
\end{remark}

\begin{example}
First, we show that RSP does not imply DRO, in general. A reflection on this result will guide our analysis to be presented later. 
Let \[R_n = (1 - \frac{1}{n}) Z_n + \frac{1}{n} S\]
where $S \sim {\cal N}(0,1)$ is a standard Gaussian with mean $0$ and unit variance, and $Z_n \sim \delta_{\frac{1}{n}}$. Let $X_n:= (R_n,Z_n) \sim P_n$. Clearly $P_n \to P = \delta_{(0,0)}$ weakly. In addition, we take  $Q(dy|x) = \mathrm{Unif}([-1,1])$, for all $x \in \mathbb{R}^2$, so that $Q$ is a non-informative channel. 

Let the cost criterion be given as:
\[J(P_n,\gamma) = \int_{\mathbb{R}^2}\int_{-1}^1 r^2 e^{r^2} (z-\gamma(y))^2 \frac{dy}{2}P_n(dr,dz),\] and observe that $\gamma_{P_n}^*(Y) = \frac{1}{n} = Z_n$, almost surely, leads to a zero cost and hence is optimal. 
Furthermore, $J(P,\gamma_{P_n}^*)= J(P,\gamma_{P}^*) = 0$ as well since $P = \delta_{(0,0)}$ and RSP holds. 

Under DRO, however, for all $n \in \mathbb{N}$, we have that
\[\inf_{\gamma  \in \Gamma} \sup_{\bar{P} \in \mathcal{B}_{1/n}^\rho(P)}  E_{\bar P}[ c(X,\gamma(Y))]  = \infty\]
since $\frac{1}{n} r^2 e^{r^2} $ is not integrable under the standard Gaussian measure for any finite $n$, and we can ensure $(Z_n-\gamma(Y_n))^2>0$ a.s.\ with positive expectation. We thus have 
\[\liminf_{n \to \infty} \inf_{\gamma \in \Gamma} \sup_{\bar{P} \in \mathcal{B}_{1/n}^\rho(P)}  E_{\bar P}[ c(X,\gamma(Y))]  = \infty \]
and DRO fails.
We note that similar phenomenon, also linked to integrability and lack of control of tails of the distribution, was observed earlier in \cite[Sec.~5.3]{obloj2021distributionally}.   
\label{DROfails}
\end{example}
\smallskip

\begin{example} We complement the previous example and show that the converse implication also, in general, fails: DRO does not imply RSP.

Let $Q(dy|x) = \mathrm{Unif}([-1,1])$, so that $Q$ is again a non-informative channel. Let 
\[
\mathbb U=[0,1], \qquad \mathbb X=\{0\}\cup\{1/n : n\in\mathbb N\}.
\]
Let $P = \delta_0$, and for $n \in \mathbb N$, $P_n = \delta_{1/n}$. Endow $\mathcal{P}(\mathbb X)$ with any metric $\rho$ which metrizes the weak convergences so that, in particular, $\rho(P_n,P) \to 0$.
 Define the cost function $c : \mathbb X \times \mathbb U \to \mathbb R_+$ by
\[
c(0, u) = u^2,\quad c(1/n, u) = \frac1n(1 - u)^2, n \in \mathbb N.
\]
Note that this cost function is bounded, measurable in x, and continuous in u for every fixed x. 
At the true prior $P=\delta_0$, 
our unique optimal action is $\gamma_P^*(Y) = 0$, and $J^*(P)=0$. 
However, at the perturbed prior $P_n=\delta_{1/n}$, 
\[
J(P_n, \gamma) = \int_{-1}^1 c(1/n, \gamma(y))dy/2 = \int_{-1}^1 \frac{1}{2n} (1-\gamma(y))^2dy.
\] 
Thus, its unique optimal action is $\gamma_{P_n}^*(Y)=1$ leading to $J^*(P_n) = 0$. However, when we apply $\gamma_{P_n}^*$ to the true model $P$, we get
\[
J(P,\gamma_{P_n}^*) = c(0,1) = 1.
\]
In particular, $J(P,\gamma_{P_n}^*) \not\to J^*(P)$ and RSP fails.

Next, we show that DRO holds. For $r > 0$, define
\[
V(r) := \inf_{\gamma\in\Gamma} \sup_{\bar{P} \in \mathcal{B}_{r}^\rho(P)} J(\bar P,\gamma).
\]
Since $J^*(P) = 0$ and the cost is nonnegative, we have that $V(r) \ge 0$. An easy upper bound is obtained taking an admissible action $\gamma(y) \equiv 0$. The function $g(x) := c(x,0)$ satisfies
\[
g(0) = 0, \qquad g(1/n) = \frac1n
\]
and hence $g \in C_b(\mathbb X)$. Since $\rho$ metrizes weak convergence, and $P = \delta_0$, we claim
\[
\sup_{\bar{P} \in \mathcal{B}_{r}^\rho(P)} \int g(x)\bar P(dx) \to 0 \qquad \text{as } r\downarrow 0.
\]
If this were false, there would exist $\eps > 0$, a sequence $r_m \downarrow 0$, and measures $\bar P_m$ with $\rho(\bar P_m, P) \le r_m$, such that
\[
\int g(x)\bar P_m(dx) \ge \eps
\]
for all $m$. However, $\rho(\bar P_m, P) \le r_m \to 0$, so $\bar P_m \to P$. Since $g \in C_b(\mathbb X)$, weak convergence gives
\[
\int g(x)\bar P_m(dx) \to \int g(x)P(dx) = g(0) = 0
\]
which is a contradiction.
Consequently,
\[
0 \le V(r) \le \sup_{\bar{P} \in \mathcal{B}_{r}^\rho(P)} J(\bar P,0) = 
\sup_{\bar{P} \in \mathcal{B}_{r}^\rho(P)} \int g(x)\bar P(dx) \to 0.
\]
Thus, $V(r) \to 0 = J^*(P)$ and DRO holds. Together with Example \ref{DROfails} above, this establishes Proposition \ref{SingleNotEquiv}.
\label{RSPfails}
\end{example}

\subsection{Equivalence between RSP and DRO notions of robustness}

Having the counterexamples above, we study equivalence conditions between the two formulations. We continue to consider the single stage stochastic control problem with cost function $c$ and initial distribution $P$. Our Standing Assumption \ref{ass:standing_static} remains in force. 

\subsubsection{Earlier results on RSP Robustness}

Consider a decision maker who computes an optimal policy, $\widetilde{\gamma}^*$, for the problem with $\widetilde{P}$ and applies it to the problem with the true prior $P$. Continuity properties of the value function, including RSP, were studied in \cite{KYSICONPrior} and we recall the relevant results now.

The first result below shows that $J^*(P,Q)$ is not necessarily continuous in prior measures under weak convergence. We will then present an upper semi-continuity result and sufficient continuity conditions.
 \begin{assumption}\label{assumptionTV}
$Q$ is continuous in total variation in the sense that as $x_n \to x$, $\|Q(dy|x_n) - Q(dy|x) \|_{TV} \to 0$.
\end{assumption}

\begin{theorem}\label{thm:weak_cont}\cite[Thms.~2.2\&2.5]{KYSICONPrior}
 \begin{itemize}
\item[(i)]    Given a channel $Q\in\mathcal{Q}$, $J^*(\cdot,Q)$ is not necessarily continuous under weak convergence. This holds even when $\mathbb{X}$, $\mathbb{Y}$, and $\mathbb{U}$ are compact and when $c$ is bounded and continuous on $\mathbb{X}\times \mathbb{U}$.
\item[(ii)] If Assumption \ref{assumptionTV} holds, $\mathbb{U}$ is compact, and $c$ is bounded continuous, then $J^*(\cdot, Q)$ is continuous.
\end{itemize}
 \end{theorem}   
 
 We equivalently say that \emph{value convergence holds} for the continuity of $J^*(\cdot,Q)$ under weak convergence. Next, we turn to RSP. 



   \begin{theorem}\label{thm:SWextension}\cite[Prop.~3.2, Thm.~3.1]{KYSICONPrior}
 \begin{itemize}
\item[(i)]    For $P_n \to P$ weakly, it is not necessarily true that $J(P,Q,\gamma_{P_n}^*)\to J^*(P,Q)$ as $n\to\infty$. This result holds even if $c$ is bounded and continuous in both $x$ and $u$.
\item[(ii)]    However, if $c(x,u)$ is bounded continuous, $\mathbb{U}$ is compact and Assumption \ref{assumptionTV} holds, then 
    $$\lim_{n\to\infty}|J(P,Q,\gamma_{P_n}^*)-J^*(P,Q)| \to 0\quad \text{and} \quad |J(P_n, Q, \gamma_{P_n}^*) - J(P, Q, \gamma_{P_n}^*)| \to 0,$$
    as $P_n \to P$ weakly. In particular, RSP holds under weak convergence.
    \end{itemize}
  \end{theorem}
 
\subsubsection{DRO Robustness and Value Convergence} \label{sec:static_DRO_ValCnv}
We discuss now the relation between DRO Robustness and Value Convergence, relations covered by (c)--(f) in Figure \ref{fig:relationsdiag}.

Robustness in the sense of DRO clearly provides an upper bound on the perturbed optimal values. This leads to upper semicontinuity. 

\begin{lemma}\label{DROimpliesuppercontinuity}
    Robustness in the sense of DRO (\ref{DRODef}) implies $J^*(\cdot, Q)$ is upper semicontinuous at $P$.  
\end{lemma}

\textbf{Proof.} Observe that

\begin{align}
\inf_{\gamma \in \Gamma} \sup_{\bar{P} \in \mathcal{B}_{r}^\rho(P)} E_{{\bar P}}[ c(X,\gamma(Y))] 
 \ge & \sup_{\bar{P} \in \mathcal{B}_{r}^\rho(P)} \inf_{\gamma \in \Gamma} E_{{\bar P}}[ c(X,\gamma(Y))] \label{eq:weak_minmax_ineq} \\
& = \sup_{\bar{P} \in \mathcal{B}_{r}^\rho(P)} E_{\bar{P}}[c(X,\gamma_{\bar{P}}^*(Y)]  \nonumber
\end{align}

That is, if DRO holds, we have
\[
\sup_{\bar{P} \in \mathcal{B}_{r}^\rho(P)} J^*(\bar P,Q) \to J^*(P,Q),\quad \text{as } r\to 0.
\]
Suppose $P_n\to P$ under $\rho$. For every $k \in \mathbb{N}$, there exists $N$
such that, for all $n \geq N$, $P_n \in \mathcal{B}_{1/k}^\rho(P)$. Therefore,
\[
\limsup_{n\to\infty}J^*(P_n,Q)
\leq
\sup_{\bar{P} \in \mathcal{B}_{1/k}^\rho(P)}
J^*(\bar P,Q).
\]
Taking $k\to\infty$ gives
\[
\limsup_{n\to\infty}J^*(P_n,Q)
\leq J^*(P,Q).
\]
Thus, $J^*(\cdot,Q)$ is upper semicontinuous at $P$.\qed

The above result is, in general, sharp: DRO may fail to imply value convergence, as the following example demonstrates. 

\begin{example}
    Consider the same setup as Example \ref{RSPfails}, however we change the cost function to be defined as
    \[
    c(0,u) = 1,\quad c(1/n,u) = 0, n \in \mathbb{N}.
    \]
    Therefore, we have
    \[
    J^*(P,Q) = 1, \qquad \text{and} \qquad J^*(P_n,Q) = 0
    \]
and, in particular, $J^*(P_n,Q) \not\to J^*(P,Q)$. However, $P\in \B_{r}^\rho(P)$ and hence 
    \[
    1=J^*(P,Q) \leq \inf_{\gamma\in\Gamma} \sup_{\bar{P}\in \B_{r}^\rho (P)} J(\bar{P},Q) \leq 1 = J^*(P,Q),\ r\geq 0.
    \]
\end{example}

To obtain value convergence we thus have to combine DRO robustness with sufficient regularity of the problem which would guarantee lower semicontinuity of the value function. We recall that the latter was established in Theorem \ref{thm:weak_cont}.
    
\begin{corollary}\label{DROimpliesvalue}
    Let $\rho$ metrize weak convergence, and suppose that $J^*(\cdot, Q)$ is lower semicontinuous at $P$. Then, robustness in the sense of DRO (\ref{DRODef}) implies value convergence. 
\end{corollary}

\textbf{Proof.} This is immediate by Lemma \ref{DROimpliesuppercontinuity} since a function which is both upper- and lower- semicontinuous is continuous.
\qed


We now turn to the opposite implication. It is not hard to see that if the DRO formulation we can interchange the order of $\inf$ and $\sup$, then DRO Robustness is equivalent to Value Convergence.
\begin{proposition}\label{prop:DRO=ValCnv}
    Suppose that \begin{equation}
    \label{eq:DROminmax}
\inf_{\gamma \in \Gamma} \sup_{\bar{P} \in \mathcal{B}_{r}^\rho(P)}  E_{\bar P}[ c(X,\gamma(Y))] = 
 \sup_{\bar{P} \in \mathcal{B}_{r}^\rho(P)} \inf_{\gamma \in \Gamma} E_{\bar P}[ c(X,\gamma(Y))].
\end{equation}
Then DRO Robusntess and value convergence are equivalent.
\end{proposition}

\textbf{Proof.} Under the assumption, we have
\begin{align*}
\bigg| \inf_{\gamma \in \Gamma} \sup_{\bar{P} \in \mathcal{B}_{1/n}^\rho(P)}   E_{{\bar P}}[ c(X,\gamma(Y))] -  E_{P}[ c(X,\gamma_P^*(Y))]  \bigg| 
= \bigg| \sup_{\bar P\in\mathcal B_{1/n}^\rho(P)} J^*(\bar P,Q) - J^*(P,Q)  \bigg|.
\end{align*}
If $P_n\to P$ then for any $k\geq 1$, all $P_n$ are in $\mathcal B_{1/k}^\rho(P)$ for $n$ large enough, and conversely any sequence $P_n \in \mathcal{B}_{1/n}^\rho(P)$ converges weakly to $P$. It follows that if value convergence fails then DRO Robustness can not hold and conversely, if DRO Robustness fails, so does the value convergence. 

We can achieve \eqref{eq:DROminmax} using Sion's minimax theorem \cite{Sion1958}. Sufficient conditions for this are ensured by endowing policies with a convex compact formulation under the Young topology under the condition that $Q(dy|x) = f(x,y) \psi(dy)$ for some reference probability measure $\psi$ and $f$ being the Radon-Nikodym derivative. See \cite{BorkarRealization} or \cite[Section 3.1]{yuksel2023borkar}. 

\subsubsection{Equivalence of RSP and DRO Robustness}

We provide two statements. First, we draw implications from the behaviour of the value function for the notions of robustness. Subsequently, we use prior results to ensure favourable behaviour in terms of the assumptions on the inputs of the problems. 

\begin{theorem}\label{thm:DRO_RSP_equivalence}
Let $\rho$ metrize weak convergence. Suppose that $J^*(\cdot, Q)$ is lower semicontinuous at $P$ and $|J(P_n, Q, \gamma_{P_n}^*) - J(P, Q, \gamma_{P_n}^*)| \to 0$ for every $P_n \in \B_{1/n}^\rho(P)$. Then,
\begin{itemize}
\item[(i)] Robustness in the sense of DRO (\ref{DRODef}) implies robustness in the sense of RSP (\ref{RSPDef}).
\item[(ii)] Suppose \eqref{eq:DROminmax} holds. Then, robustness in the sense of DRO is equivalent to robustness in the sense of RSP under weak convergence.
\end{itemize}
\end{theorem}

\textbf{Proof.} (i) Suppose DRO holds. By Corollary \ref{DROimpliesvalue}, we have that $J^*(P_n,Q) \to J^*(P,Q)$. Observe that
\[
|J(P,Q,\gamma_{P_n}^*)-J^*(P,Q)| \le |J(P,Q,\gamma_{P_n}^*) -J(P_n,Q,\gamma_{P_n}^*)| + |J^*(P_n,Q) - J^*(P,Q)| \to 0
\]
by our assumptions. Thus, RSP holds.

(ii) By Proposition \ref{prop:DRO=ValCnv} DRO is equivalent to value convergence under weak convergence. Therefore,
\[
|J^*(P_n,Q) - J^*(P,Q)| \le |J(P_n,Q,\gamma_{P_n}^*) - J(P,Q,\gamma_{P_n}^*)| + |J(P,Q,\gamma_{P_n}^*)-J^*(P,Q)|
\]
which goes to $0$ provided RSP holds. Thus, DRO is equivalent to RSP. \qed

The above offered a useful formulation but relied on hard to verify assumptions imposed directly on the behaviour of the value function. We now leverage prior results to provide sufficient conditions for which DRO, value convergence, and RSP hold simultaneously. 


\begin{theorem}\label{thm:suffEquiv}
    Suppose $c(x,u)$ is bounded and continuous, $\mathbb{U}$ is compact and Assumption \ref{assumptionTV} holds. Then DRO, value convergence, and RSP hold under weak convergence.
\end{theorem}

\textbf{Proof.} Let $\rho$ metrize weak convergence. Theorems \ref{thm:weak_cont} and \ref{thm:SWextension} show that value converenge and RSP both hold. 
It suffices to show that DRO holds. We have
\[
\sup_{\bar P\in\mathcal B_{1/n}^\rho(P)}J(\bar P,Q,\gamma_P^*) \geq \inf_{\gamma\in\Gamma}\sup_{\bar P\in\mathcal B_{1/n}^\rho(P)}J(\bar P,Q,\gamma)\geq J^*(P,Q),
\]
where the first inequality follows by fixing the control $\gamma_P^*$ and the by $P\in\mathcal B_{1/n}^\rho(P)$.
Under our assumptions, $\int c(x,\gamma_P^*(y))Q(dy|x)\in C_b(\mathbb X)$ and since $\rho$ metrizes weak convergence,
\[
\sup_{\bar P\in\mathcal B_{1/n}^\rho(P)}\left|\int \int c(x,\gamma_P^*(y))Q(dy|x)\bar P(dx)-\int \int c(x,\gamma_P^*(y))Q(dy|x)P(dx)\right|\to 0.
\]
Therefore, we have
\begin{align*}
J^*(P,Q)\leq \sup_{\bar P\in\mathcal B_{1/n}^\rho(P)}J^*(\bar P,Q) &\leq 
\inf_{\gamma\in\Gamma}\sup_{\bar P\in\mathcal B_{1/n}^\rho(P)}J(\bar P,Q,\gamma)\\ & \leq \sup_{\bar P\in\mathcal B_{1/n}^\rho(P)}J(\bar P,Q,\gamma_P^*) -J^*(P,Q) +J^*(P,Q) \nonumber \\
& \le \sup_{\bar P\in\mathcal B_{1/n}^\rho(P)} \left| J(\bar P,Q,\gamma_P^*) -J^*(P,Q)\right|+J^*(P,Q) \nonumber \nonumber
\end{align*}
where the second inequality is the usual weak min-max inequality as in \eqref{eq:weak_minmax_ineq}. The last term goes to $J^*(P,Q)$ as $n\to\infty$: Suppose not. Then, there exists $\epsilon > 0$ and a subsequence $P_{n} \in\mathcal B_{1/n}^\rho(P)$ such that $\left| J(\bar P_n,Q,\gamma_P^*) -J^*(P,Q)\right| \geq \epsilon/2$. However, $P_n \to P$, leading to a contradiction. We thus conclude that robustness in the sense of DRO holds. 
\qed

We note that the last chain of inequalities also implies that \eqref{eq:DROminmax} holds. 
The above discussion provides insights and conditions that will be useful in the analysis to follow.

\section{Dynamic (Multi-Stage) Stochastic Control Optimization}


We now consider a multi-stage setup. Let $\mathbb{X}$ denote a Borel space which is the state space of a  controlled Markov process and $\mathbb{U}$ is the control action space. 
Here and throughout the paper $\Zplus$ denotes the set of non-negative integers and $\mathbb{N}$ denotes the set of positive integers. 

The update rules of the system are determined by (\ref{eq_control}) and the following: We have $X_0 \sim P$ and, for $B\in \mathcal{B}(\mathbb{X}\times \mathbb{Y}), t\in \mathbb{N}$,
\begin{align*}
 \mathrm{Prob} & \biggl(  X_t \in B \, \bigg|\, (X,U)_{[0,t-1]}=(x,u)_{[0,t-1]} \biggr) = \int_B \T(dx_t|x_{t-1}, u_{t-1}),  
 \end{align*}
where $\T$ is the transition kernel of the model which is a stochastic kernel from $\mathbb{X}\times
\mathbb{U}$ to $\mathbb{X}$.

Using stochastic realization results (see \cite[Lemma 1.2]{gihman2012controlled} or \cite[Lemma 3.1]{BorkarRealization}), the process defined above can be represented in functional form as follows:
\begin{align}\label{controlledMarkovS}
X_{t+1} = f(X_t,U_t, W_t)
\end{align}
for some measurable function $f$ with $\{W_t\}$ being an independent and identically distributed (i.i.d.) system noise process, which is also independent of $X_0$. Here, the first equation represents the transition kernel $\T$ as it captures the relation of the most recent state and action variables to the upcoming state. From this representation it can be seen that the kernel is determined by the function $f$ and the probability model of the noise $W_t$. 
Let 
\[
I_t=\{X_{[0,t]},U_{[0,t-1]}\}, \quad t \in \mathbb{N}, \quad
  \quad I_0=\{X_0\},
\]
where
\begin{equation}
\label{eq_control}
U_t=\gamma_t(I_t),\quad t\in \Zplus,
\end{equation}
are the $\mathbb{U}$-valued control
actions and 
\[X_{[0,t]} = \{X_s,\, 0 \leq s \leq t \}, \quad U_{[0,t-1]} =
  \{U_s, \, 0 \leq s \leq t-1 \}.\]

We define $\Gamma_{AD}$ to be the set of all such deterministic admissible policies. If $\gamma = \{\gamma_t, t \in \mathbb{Z}_+\}$ with $U_t = \gamma_t(X_t)$ for all $t \in \mathbb{Z}_+$, then $\gamma$ is said to be a deterministic Markov policy and belong to the set of Markov policies $\Gamma_{MD}$. If $\gamma = \{\gamma_t, t \in \mathbb{Z}_+\} \in \Gamma_{MD}$ with $\gamma_t \equiv \kappa: \mathbb{X} \to \mathbb{U}$ for some fixed $\kappa$, then $\gamma$ is said to be stationary and we denote by $\Gamma_{SD}$ the set of all stationary policies. In our paper, the focus will be on Markov and stationary policies (which is without loss for optimal stochastic control, but may be so under the DRO formulation). We will also allow for randomized policies in our analysis, and accordingly in the above the image of $\gamma_t$ is expanded to be ${\cal P}(\mathbb{U})$ valued; in other words (e.g. by \cite[Lemma 3.1]{BorkarRealization}) for a Markov policy, $U_t = \gamma_t(x_t,r_t)$ for some independent noise variable $r_t$; we denote the set of possibly randomized Markov policies by $\Gamma_M$ and the set of possibly randomized stationary policies by $\Gamma_S$.

We let the objective of the agent (decision maker) be the minimization of the infinite horizon discounted cost, 
\begin{align}\label{DiscountedOpt}
    J_{\beta}(P,{\cal T},\gamma,c)= E_P^{{\cal T},\gamma}\left[\sum_{t=0}^{\infty} \beta^t c(X_t,U_t)\right]
\end{align}
\noindent for some discount factor $\beta \in (0,1)$, over the set of admissible policies $\gamma\in\Gamma$, where $c:\mathbb{X}\times\mathbb{U}\to\R$ is a Borel-measurable stage-wise cost function and $E_P^{{\cal T},\gamma}$ denotes the expectation with initial state probability measure $P$ and transition kernel ${\cal T}$ under policy $\gamma$. Note that $P\in\mathcal{P}(\mathbb{X})$, where we let $\mathcal{P}(\mathbb{X})$ denote the set of probability measures on $\mathbb{X}$. As before, we may omit the arguments are fixed and do not vary and, e.g., write $J_{\beta}(P,{\cal T},\gamma)$ or $J_{\beta}(P,{\cal T})$ etc. We define the value function for the discounted infinite horizon setup as a function of the priors and the transition kernels as
\begin{align*}
  J_{\beta}^*(P,{\cal T})&=\inf_{\gamma\in\Gamma} J_{\beta}(P,{\cal T},\gamma).
\end{align*}

%
%
%
%
%
%

As in the single-stage problem presented earlier, we compare two formulations of robustness. And in analogy to the static case, we relate these to the continuity of the value function. 
Let $\{{\cal{T}}_{n}, n\in\mathbb{N}\}$ be a sequence of transition kernels  which converge in some sense to ${\cal T}$:  ${\cal T}_n \to {\cal T}$.

\noindent{\bf Value Convergence and Continuity in Models}
We say that \emph{value convergence} holds if:
\begin{align*}
  J_\beta^*(P,{\cal T}_n)\to J_\beta^*(P,{\cal T}).
\end{align*}
The first notion of robustness relates to using the slightly wrong policy under the correct model. 
Suppose that $\gamma_{{\cal T}_n}^*$ is an optimal policy designed for ${\cal T}_n$.

\noindent{\bf Robustness in Stability to Perturbation (RSP).} 
We say that RSP holds if when $\gamma_{{\cal T}_n}^*$ is applied under the true model ${\cal T}$, the values converge:
\begin{align}\label{RSPDynamicCase}
  J_{\beta}(P, {\cal T}, \gamma_{{\cal T}_n}^*) \to  J_{\beta}^*(P,{\cal T}).
\end{align}

\noindent{\bf Robustness in Terms of (Asymptotic) Distributionally Robust Optimization (DRO)}

We must first note that a mathematical formulation of what it means to be a DRO formulation in a dynamic MDP is non-trivial and there are several distinct formulations (see e.g. \cite{li2025rectangularity,wang2026lipschitz} where a variety of formulations are presented and compared and \cite{blanchet2025distributionally} who notes that even fundamental
problems involving how to formulate distributionally robust Markov decision processes based on
the sequentially available information for the leader (minimizer) and the follower (maximizer) are significantly non-trivial. Often, a dynamic programming formulation is imposed apriori: to this end, we should emphasize that in the theory of dynamic games, what the leader knows may lead to formulations where dynamic programming principle may or may not be applicable (see e.g. \cite[Section 10.2.6]{YukselBasarBook24} where distinction between global vs. stage-wise Stackelberg formulations are compared; see also \cite{basar1979stochastic,basols99}). Under global (Stackelberg equilibrium with Leader Commitment) solution concept, the leader announces the entire collection of policies (over the time horizon) and the follower responds: in this case, the value at a particular time is no longer independent of the history and standard dynamic programming is no longer applicable. Under stage-wise Stackelberg equilibrium, however, one may indeed resort to dynamic programming, and it is this notion that we will pursue in our formulation of DRO in the dynamic setting. In particular, one may also view the problem to be where the leader and the follower utilize stage-wise Markov policies, the leader announces a stage-wise policy and the follower responds given the leader's commitment at the particular time-stage. Further discussions and comparative analyses are studied in \cite{pichler2021mathematical,gao2024data}.

Accordingly, a natural candidate is to consider the following, where stationary policies are considered:
\begin{align}\label{DRODynamicCase}
\lim_{ n \to \infty} \bigg| \inf_{\gamma \in \Gamma_M} \sup_{\bar{\T}: \rho(\bar{\T}, \T) \leq \frac{1}{n}}  J_{\beta}(P, \bar{\T},c, \gamma) -  J_{\beta}^*(P,{\cal T},c) \bigg| = 0,
\end{align}
or a generalization where the leader and the follower are allowed to include time-dependent (Markov) policies. A corollary of our analysis via dynamic programming will be to show that a time-dependent relaxation is redundant in this case, and the above does capture a DRO formulation even when the maximizer is allowed to select the kernel depending on the time stage.

In analogy to our motivating study of the static setting, in general the two notions of robustness are distinct. 
\begin{theorem} \label{DynamicNotEquiv}In the dynamic setup, we have that in general,
\begin{itemize}
    \item[(i)] Robustness in the sense of RSP (\ref{RSPDynamicCase}) does not imply robustness in the sense of DRO (\ref{DRODynamicCase}), and
    \item[(ii)] Robustness in the sense of DRO (\ref{DRODynamicCase}) does not imply robustness in the sense of RSP (\ref{RSPDynamicCase}).
\end{itemize}
\end{theorem}
\textbf{Proof.} Part (i) follows from Example \ref{DDROfails}, while part (ii) follows from Example \ref{DRSPfails}. \qed

In the rest of this section, we first consider abstract conditions under which the formulations of robustness are equivalent, and then we study an explicit construction for which all robustness formulations hold in the weak convergence and TV cases respectively. 


\subsection{Dynamic DRO Convergence and Value Convergence}
We start with general results linking continuity of the value function and the DRO formulation. The results are analogous to the single-stage ones established in Section \ref{sec:static_DRO_ValCnv}. 
The discussion here is general, specifically we do not discuss the choice of the ambiguity sets, we only assume they shrink with respect to some metric $\rho$ as $n\to\infty$. We will see later that suitably stronger notions of convergence will automatically give us value convergence and RSP robustness. 

\begin{proposition}\label{prop:dynamicDROimpliesvalue}
Suppose that robustness in the sense of DRO (\ref{DRODynamicCase}) holds with respect to some metric $\rho$ at $\T$. Then $J_\beta^*(P,\cdot)$ is upper semicontinuous at $\T$ with respect to $\rho$. In particular, if DRO holds and $J_\beta^*(P,\cdot)$ is lower semicontinuous at $\T$ then $J_\beta^*(P,\cdot)$ is continuous. 
\end{proposition}

\textbf{Proof.}
By the minimax inequality,
\[
\inf_{\gamma\in\Gamma}\sup_{{\cal R}\in{\cal B}^\rho_{1/n}(\T)} J_\beta(P,{\cal R},c,\gamma) \geq \sup_{{\cal R}\in{\cal B}^\rho_{1/n}(\T)} \inf_{\gamma\in\Gamma} J_\beta(P,{\cal R},c,\gamma) = \sup_{{\cal R}\in{\cal B}^\rho_{1/n}(\T)} J_\beta^*(P,{\cal R},c).
\]
Since $\T\in{\cal B}^\rho_{1/n}(\T)$,
\[
J_\beta^*(P,\T,c) \leq \sup_{{\cal R}\in{\cal B}^\rho_{1/n}(\T)} J_\beta^*(P,{\cal R},c).
\]
Therefore, DRO robustness implies
\[
\sup_{{\cal R}\in{\cal B}^\rho_{1/n}(\T)} J_\beta^*(P,{\cal R},c) \to J_\beta^*(P,\T,c).
\]
Suppose ${\cal R}_n\to \T$ under $\rho$. For every $k \in \mathbb{N}$, there exists $N$ such that, for all $n \geq N$, ${\cal R}_n \in \mathcal{B}_{1/k}^\rho(\T)$. Therefore,
\[
\limsup_{n\to\infty}J^*_\beta(P,{\cal R}_n,c) \leq \sup_{{\cal R} \in \mathcal{B}_{1/k}^\rho(\T)} J^*_\beta(P,{\cal R}, c).
\]
Taking $k\to\infty$ gives
\[
\limsup_{n\to\infty}J_\beta^*(P, {\cal R}_n,c) \leq J^*_\beta(P,\T,c).
\]
Thus, $J^*_\beta(P,\cdot,c)$ is upper semicontinuous at $\T$. For the final statement, a function which is both lower- and upper- semicontinuous is continuous. 
\qed

%

\subsection{Equivalence of RSP and DRO}

Before we provide sufficient conditions for which the robustness formulations hold simultaneously, we provide a similar argument to Theorem \ref{thm:DRO_RSP_equivalence}, but for the dynamic case. Note, using Sion's minimax theorem in the global problem is non-trivial and requires much stronger assumptions than in the single-stage case. In the following theorem, we initially assume a minimax identity which we will later establish under stage-wise minimax interchange together with rectangularity, measurable selection and gluing, and dynamic programming.

\begin{theorem}\label{thm:dynamicDRO_RSP_equivalence}
Suppose that $J_\beta^*(P,\cdot, c)$ is lower semicontinuous at $\T$ and $|J_\beta(P,{\cal R}_n, c, \gamma_{{\cal R}_n}^*) - J_\beta(P, \T, c, \gamma_{{\cal R}_n}^*)| \to 0$ for every ${\cal R}_n \in \B_{1/n}^\rho(\T)$. Then,
\begin{itemize}
\item[(i)] Robustness in the sense of DRO (\ref{DRODynamicCase}) implies robustness in the sense of RSP (\ref{RSPDynamicCase}).
\item[(ii)] Suppose further that 
\[
\inf_{\gamma \in \Gamma}\sup_{{\cal R} \in B_{1/n}^\rho(\T)} J_\beta(P, {\cal R}, c, \gamma) = \sup_{{\cal R} \in \B_{1/n}^\rho(\T)} \inf_{\gamma \in \Gamma} J_\beta(P, {\cal R} , c, \gamma)
\]
for every $n$. Then, robustness in the sense of DRO is equivalent to robustness in the sense of RSP under $\rho$.
\end{itemize}
\end{theorem}

\textbf{Proof.} (i) Suppose DRO holds. By Proposition \ref{prop:dynamicDROimpliesvalue}, $J^*_\beta(P,{\cal R}_n,c)\to J_\beta^*(P, \T, c)$. Thus,
\begin{align}
|J_\beta(P,\T,c,\gamma_{{\cal R}_n}^*) -J_\beta^*(P,\T,c)| \le &|J_\beta(P,\T,c,\gamma_{{\cal R}_n}^*) -J_\beta(P,{\cal R}_n,c, \gamma_{{\cal R}_n}^*)| \nonumber\\ &+ |J_\beta^*(P,{\cal R}_n,c) -J_\beta^*(P,\T,c)|\to 0 \nonumber
\end{align}
by our assumption. Thus, RSP holds.

(ii) By the minimax identity, we have,
\[
\inf_{\gamma\in\Gamma}\sup_{{\cal R}\in\mathcal B_{1/n}^\rho(\T)} J_\beta(P, {\cal R},c ,\gamma) = \sup_{{\cal R}\in\mathcal B_{1/n}^\rho(\T)} J^*_\beta(P, {\cal R},c).
\]
Therefore,
\begin{align}
|J_\beta^*(P,{\cal R}_n,c) -J_\beta^*(P,\T,c)| \le &|J_\beta(P,{\cal R}_n,c, \gamma_{{\cal R}_n}^*) - J_\beta(P,\T,c,\gamma_{{\cal R}_n}^*) | \nonumber\\ &+ |J_\beta(P,\T,c,\gamma_{{\cal R}_n}^*) -J_\beta^*(P,\T,c)|\to 0 \nonumber
\end{align}
which goes to $0$ provided RSP holds. Thus, DRO is equivalent to RSP. \qed

Given the above analysis, we subsequently focus on establishing sufficient conditions under which the abstract hypothesis in Theorem \ref{thm:dynamicDRO_RSP_equivalence} hold. This will provide explicit conditions under which DRO, value convergence, and RSP robustness hold.

\subsection{Robustness in the Sense of RSP under Continuous Weak Convergence}


We start with the notion of RSP, which has recently been studied in \cite{kara2020robustness}. First, we stress that pointwise weak convergence is typically not strong enough to provide value convergence or robustness. 

\begin{theorem}\label{weakneg_fully}\cite{kara2020robustness}
Pointwise weak convergence of $\T_n \to \T$ (that is,  $\T(\cdot|x_n,u_n)\to\T(\cdot|x,u)$ weakly for every $x\in\mathbb{X}$ and $u\in\mathbb{U}$) does not necessarily imply value convergence \eqref{RSPDynamicCase}, even when the prior distributions are the same and $c(x,u)$ is continuous and bounded in $\mathbb{X}\times \mathbb{U}$.
\end{theorem} 

\begin{theorem}\label{robust_counter_fully}\cite{kara2020robustness}
Suppose $\T(\cdot|x_n,u_n)\to\T(\cdot|x,u)$ weakly for every $x\in\mathbb{X}$ and $u\in\mathbb{U}$ and $(x_n,u_n)\to (x,u)$. Let $\gamma_{{\cal T}_n}^*$ be optimal for ${\cal T}_n$. It is not true in general that $J_\beta(\T,\gamma_{{\cal T}_n}^*)\to J_\beta(\T,\gamma_{{\cal T}}^*)$ that is, (\ref{RSPDynamicCase}) may not hold, even when $\mathbb{X}$ and $\mathbb{U}$ are compact and $c$ is continuous and bounded on $\mathbb{X}\times\mathbb{U}$.
\end{theorem}

To ensure value convergence, we need to impose continuous weak convergence.

\begin{assumption}\label{weak_assmp}
\begin{itemize}
\item[(a)] [Continuous Weak Convergence of Kernels] The sequence of transition kernels $\T_n$ satisfies the following: $\{\T_n(\cdot|x_n,u_n),n\in\mathbb{N}\}$ converges weakly to $\T(\cdot|x,u)$ for any sequence $\{x_n,u_n\}\subset\mathbb{X}\times\mathbb{U}$ and $x,u \in \mathbb{X}\times\mathbb{U}$ such that $(x_n,u_n)\to (x,u)$.
\item [(b)] [Weak Feller] The stochastic kernels $\T$ and $\{\T_n\}$ are weakly continuous.
\item[(c)] The stage-wise cost function $c(x,u)$ is non-negative, bounded, and continuous on $\mathbb{X} \times \mathbb{U}$.
\item [(d)] $\mathbb{U}$ is compact. 
\end{itemize}
\end{assumption}

%
%
We have the positive result under continuous weak convergence:
 
\begin{theorem}\label{fully_weak_suff_cont}\cite{kara2020robustness}
Under Assumption \ref{weak_assmp}, $J_\beta(\T_n,\gamma_{{\cal T}_n}^*)\to J_\beta(\T,\gamma_{{\cal T}}^*)$ for any initial state $x_0$, as $n\to \infty$.
\end{theorem}

To establish that RSP holds, we need the optimal policies to be identical for every initial point in the sense that, for every $n$, $\gamma_n^*$ is optimal for every $x_0\in\mathbb{X}$ (under the model $\T_n$). A sufficient condition for this property is that $\gamma_n^*$ solves the discounted cost optimality equation (DCOE) for every initial point. Specifically, we say that 
a policy $\gamma^*\in\Gamma$ solves the discounted cost optimality equation and is optimal if it satisfies
\begin{align}\label{DCOEOptx}
J_\beta^*(\T,x)=c(x,\gamma^*(x))+\beta \int J_\beta^*(\T,x_1)\T(dx_1|x,\gamma^*(x)).
\end{align}
Thus, a policy is optimal for every initial point if it satisfies the DCOE for all initial points $x\in\mathbb{X}$. The notation $J_\beta^*(\T,x_1)$ naturally replaces $J_\beta^*(\T,P)$ where $P=\delta_{x_1}$. We will use analogous notation below. 
\begin{theorem}\label{robust_fully}\cite{kara2020robustness} [RSP Robustness under Continuous Weak Convergence]
Suppose Assumption \ref{weak_assmp} holds and that $\gamma_{{\cal T}_n}^*$ is optimal for any initial point for the kernel $\T_n$ (in the sense of satisfying (\ref{DCOEOptx})). Then 
RSP holds, that is $J_\beta(\T,\gamma_{{\cal T}_n}^*)\to J_\beta(\T,\gamma_{{\cal T}}^*)$ for any initial point $x_0$.
\end{theorem}

\subsection{Robustness under DRO}

\subsubsection{Instances of the minimax theorem and on the choice of kernel neighbourhoods}
We want to limit ourselves to the study of DRO \eqref{DRODynamicCase} in a setting where Sion's minimax theorem holds. This means we should allow for randomized policies unless convexity in actions is imposed during dynamic programming; we refer the reader to \cite{bauerle2022distributionally} which considered a more restrictive model on the ambiguity set and accordingly imposed convexity of the value functions in the deterministic actions. This, however, limits the applicability; see \cite[Lemma 4 and Remark 3]{bauerle2022distributionally}. Note also that the setup below is different with respect to the formulation in \cite{bauerle2022distributionally} which considered ambiguity in the distribution of the driving noise and the functional form (or the stochastic realization form of a kernel; see \cite[Lemma F]{aumann1961mixed}, \cite[Lemma 1.2]{gihman2012controlled}, or \cite[Lemma 3.1]{BorkarRealization}) was taken to be known and fixed. 

We start by observing that an arbitrary metric $\rho$ may not have convex metric balls. Accordingly, throughout this section we restrict our attention to integral probability metrics on $\P (\mathbb{X})$ of the form
\begin{equation}\label{eq:def_rhoF}
\rho_\F (\pi_1, \pi_2) := \sup_{f \in \F} \bigg | \int f d\pi_1 -\int fd\pi_2 \bigg|, 
\end{equation}
where $\F$ is some function class. We have that these balls are indeed convex as, for $\mu \in \P(\mathbb{X})$, $r>0$, $\pi_1, \pi_2 \in \B_r^{\rho_\F} (\mu)$, and $\lambda \in [0,1]$, we have

\begin{align}
    \rho_\F (\lambda \pi_1 + (1-\lambda)\pi_2, \mu) & = \sup_{f \in \F} \bigg | \lambda \bigg (\int f d\pi_1 - \int f\mu \bigg ) + (1-\lambda) \bigg ( \int fd\pi_2 - \int f d\mu \bigg) \bigg | \nonumber\\
    & \le \lambda \rho_\F(\pi_1, \mu) + (1-\lambda) \rho_\F(\pi_2, \mu) \le r . \label{convexAmbig}
\end{align}
The canonical choice for us is $\F = \{f: \|f\|_{Lip}\land \|f\|_\infty \le 1\}$, bounded Lipschitz functions, which metrises weak convergence as required. But $1$-Wasserstein distance, corresponding to taking $\F = \{f: \|f\|_{Lip}\le 1\}$ is also natural if we only consider measures with first moments, or work on a compact space. We note also that convexity holds under total variation distance which we consider later in Section \ref{sec:TV_dynamic}. 

In the following, we again assume that ${\cal T}$ and the approximating kernels ${\cal R}$ are weakly continuous kernels, i.e., are weakly Feller. 
We allow for randomized policies and also require that the set of allowable transition kernels at any state $x$, denoted with ${\cal D}_x$, is compact. This, in turn, requires equi-continuity conditions on $\{ {\cal T}(\cdot |x, \cdot): \mathbb{U} \to {\cal P}(\mathbb{X}) \} \in {\cal D}_x$ so that this family is weakly compact by an application of a generalized Arzela-Ascoli theorem  \cite[Theorem 1.6.14]{PaWi18} (see \cite[Theorem 4.2 and Remark 8]{saldi2025kernel}). Let for a bounded continuous function $J$, 
\begin{align} \label{simpRecursion}
g_J(x,\gamma,R) := \int \bigg (c(x,u) + \beta \int J(x')R(dx'|x,u) \bigg) \gamma(du|x).
\end{align}
For the DRO value used in \eqref{DRODynamicCase}, in line with \eqref{DCOEOptx}, we consider 
\begin{equation}\label{StageWiseDP}
  \min_{\gamma(du|x) \in {\cal P}(\mathbb{U})} \sup_{{\cal R} \in {\cal D}^n_x }g_J(x,\gamma,R), 
 \end{equation}
where
\begin{align}\label{statewiseEquiKernels}
    {\cal D}^{n}_x := \bigg \{ {\cal R}(\cdot|x,\cdot) \in C(\mathbb{U},\P(\mathbb{X})) : \; &\sup_{u \in \mathbb{U}} \rho({\cal R}(\cdot|x,u), \T(\cdot|x,u)) \le \frac1n,  \nonumber\\ 
    & u \mapsto {\cal R}(\cdot|x,u) \text{ is uniformly equicontinuous} \bigg \} ,
\end{align}
and the global ambiguity class of kernels is defined as
\begin{align}\label{globalEquiKernels}
    {\cal D}^n := \bigg \{ {\cal R} : \;  x \mapsto {\cal R}(\cdot| x, \cdot) \text{ is measurable}, {\cal R}(\cdot|x,\cdot) \in {\cal D}^n_x \text{ for every } x\in\mathbb{X} \bigg \}.
\end{align}

We recall the following:
\begin{lemma}\cite[Theorem 2.12]{OmarModelLearningAverage}\label{lem:equicontKernels}
Suppose $\rho=\rho_\F$ metrizes weak convergence. If $\mathbb{U} \ni u \mapsto {\cal R}(\cdot |x, \cdot) \in {\cal P}(\mathbb{X})$ is uniformly equicontinuous, $\mathbb{U}$ compact and ${\cal P}(\mathbb{X})$ is compact, then ${\cal D}^n_x$ is weakly pre-compact. 
\end{lemma}

Since ${\cal P}(\mathbb{X})$ is compact every sequence ${\cal R}(\cdot |x, u_n)$ would have a converging subsequence which would be a probability measure, it follows that ${\cal D}^n_x$ is closed and we can then strengthen the result above to ${\cal D}^n_x$ being compact. Thus, ${\cal D}^{n}_x$ is a compact sets of kernels under the supremum norm (where the pointwise convergence is under weak convergence). Convergence in this norm implies continuous weak convergence \cite[Section 5.1.1]{saldi2025kernel} or \cite[Proposition 2.8]{OmarModelLearningAverage} when ${\cal T}$ is weak Feller.


The above assumptions and results together give us that (i) for each fixed $x$, the spaces of policies and perturbations are convex and compact, (ii) the integrand is linear both in $\gamma(\cdot | x)$ and ${\cal R}(\cdot |x,u)$ when the other one is fixed, and (iii) also continuous in either one if $J$ is, and if ${\cal R}(\cdot | x,u)$ is a weakly continuous kernel. Accordingly, $\min$ and $\max$ can be interchanged and the analysis of
\[  \sup_{{\cal R}(\cdot | x,u) \in {\cal D}^n_x } \min_{\gamma(du|x) \in {\cal P}(\mathbb{U})}  g_J(x,\gamma,R),
\]
becomes an instance of that for value convergence when kernels converge pointwise weakly. However, as we observed in Theorem \ref{robust_counter_fully}, pointwise convergence is not sufficient and continuous weak convergence is needed in view of Theorem \ref{robust_fully}. Since uniform convergence implies continuous weak convergence \cite[Section 5.1.1]{saldi2025kernel} or \cite[Proposition 2.8]{OmarModelLearningAverage} as $n \to \infty$, given that ${\cal T}$ is weakly continuous, robustness holds under such convergence.

\subsection{Value iterations under DRO}
Having motivated our choice of ambiguity sets, let us re-state the DRO property we consider:

\begin{align}\label{DRODynamicCase_v2}
\lim_{ n \to \infty} \bigg| \inf_{\gamma \in \Gamma} \sup_{{\cal R} \in {\cal D}^n}  J_{\beta}(P, \bar{\T},c, \gamma) -  J_{\beta}^*(P,{\cal T},c) \bigg| = 0.
\end{align}
To approximate the first term, the DRO value function, we introduce natural iteration equations.  
Let $J^n_0 \equiv 0$ and for $m > 0$:
\begin{align}\label{StageWiseDPRest}
J_{m+1}^n(x) =  \min_{\gamma(du|x) \in {\cal P}(\mathbb{U})} \sup_{{\cal R}(\cdot|x,\cdot) \in {\cal D}^n_x}  g_{J_m^n}(x,\gamma,R) ,
\end{align}
where $g_J(x,\gamma,R)$ was defined in \eqref{simpRecursion}. For the rest of this section, we impose the following assumption.
\begin{assumption}\label{assumption:weakDRO}
Suppose that $c: \mathbb{X} \times \mathbb{U} \to \mathbb{R}$ is continuous and bounded, and let $\T$ be a weakly continuous stochastic kernel. Let $\F$ be a function class such that $\rho=\rho_\F$ in \eqref{eq:def_rhoF} metrizes weak convergence on $\P(\mathbb{X})$. Let the uncertainty sets be characterized by ${\cal R} \in {\cal D}^n$, where each ${\cal R}$ is also weakly continuous, and $x\mapsto {\cal D}^n_x$ is continuous. 
\end{assumption}

To simplify some of the notation, for $(x, \gamma, q) \in \mathbb{X}\times \P(\mathbb{U})\times{\cal D}^n_x$, where $\P(\mathbb{U})$ is endowed with the weak topology and ${\cal D}^n_x$ with the supremum topology. As $q\in {\cal D}^n_x$ depends on $x$, we will sometimes use ${\cal R}(\cdot|x,\cdot):=q(\cdot|\cdot)$.

\begin{proposition}\label{prop:weakDPwelldefined}
Consider (\ref{DiscountedOpt}) and the DRO formulation (\ref{DRODynamicCase_v2}). 
Suppose that Assumption \ref{assumption:weakDRO} holds. Then, the iteration step defined by (\ref{StageWiseDPRest}) is a well-defined contraction with contraction rate $\beta$ and the iterations converge to a fixed point $J_\infty^n \in C_b(\mathbb{X})$: 
\[
\lim_{m\to\infty} ||J_m^n - J_\infty^n||_\infty = 0.
\]
\end{proposition}

\textbf{Proof.}
We first note that the compactness and convexity of ${\cal D}^n_x$ follows directly from Lemma \ref{lem:equicontKernels} and from our choice of convex metrics.

Let $\mathbb{X}_3(\cdot): \mathbb{X}_1 \ni x \mapsto \mathbb{X}_3(x) \in  2^{\mathbb{X}_3}$ denote a set valued map. Now, observe that for a continuous and bounded function 
\[g: \bigg\{(x,u,v) \in  \mathbb{X}_1 \times \mathbb{X}_2 \times \mathbb{X}_3: (x,u,v) \in \mathbb{X}_1 \times \mathbb{X}_2 \times \mathbb{X}_3(x) \bigg\} \to  \mathbb{R},\] if $\mathbb{X}_2$ is compact and $\mathbb{X}_3(x): x \to 2^{\mathbb{X}_3}$ is upper semi-continuous and compact valued, then $G(x) := \min_{u \in \mathbb{X}_2} \max_{v \in \mathbb{X}_3(x)}g(x,u,v)$ is continuous in $x$ (see e.g. \cite[Lemma 5.2]{yuksel2020control} for this standard result). We have that $\mu \mapsto \int Jd\mu$ is continuous under weak convergence and $x\mapsto {\cal D}^n_x$ is continuous. Thus, $g_J$ in (\ref{simpRecursion}) is jointly continuous in $(x,\gamma, q)$. By the compactness of $\P(\mathbb{U})$ and ${\cal D}^n_x$, we have for $J^n_m \in C_b(\mathbb{X})$, 
\begin{align}\label{minmaxcontn}
J_{m+1}^n(x) = \min_{\gamma(\cdot|x)\in \P(\mathbb{U})} \sup_{q \in {\cal D}^n_x} g_{J_m^n}(x,\gamma, q) \in C_b(\mathbb{X}) =: \mathbb{T}^{n}(J_m^n).
\end{align} 
Now, observe that the iterations defined by (\ref{StageWiseDPRest}) are well-defined and define a contraction with contraction rate $\beta$ which follows from the argument that for any $J_m^n,\bar{J}_m^n \in C_b(\mathbb{X})$:
\begin{align}
&\bigg| \min_{\gamma(\cdot|x) \in {\cal P}(\mathbb{U})} \sup_{{\cal R}(\cdot|x,\cdot) \in {\cal D}^n_x}  \int \bigg(c(x,u) + \beta \int {\cal R}(dx'|x,u) J_m^n(x') \bigg) \gamma(du|x)   \nonumber \\
& \quad - \min_{\gamma(\cdot|x) \in {\cal P}(\mathbb{U})} \sup_{{\cal R}(\cdot|x,\cdot) \in {\cal D}^n_x}  \int \bigg(c(x,u) + \beta \int {\cal R}(dx'|x,u) \bar{J}_m^n(x') \bigg) \gamma(du|x)  \bigg| \nonumber  \\
& \leq  \max_{\gamma(\cdot|x) \in {\cal P}(\mathbb{U})} \bigg| \sup_{{\cal R}(\cdot|x,\cdot) \in {\cal D}^n_x}  \int \bigg(c(x,u) + \beta \int {\cal R}(dx'|x,u) J_m^n(x') \bigg) \gamma(du|x)   \nonumber \\
& \quad \qquad \qquad \qquad -   \sup_{{\cal R}(\cdot|x,\cdot) \in {\cal D}^n_x}  \int \bigg(c(x,u) + \beta \int {\cal R}(dx'|x,u) \bar{J}_m^n(x') \bigg) \gamma(du|x)  \bigg| \nonumber \\
&\leq  \max_{\gamma(\cdot|x) \in {\cal P}(\mathbb{U})} \sup_{{\cal R}(\cdot|x,\cdot) \in {\cal D}^n_x} \bigg| \int \bigg(c(x,u) + \beta \int {\cal R}(dx'|x,u) J_m^n(x') \bigg) \gamma(du|x)   \nonumber \\
&\qquad \qquad \qquad \qquad \qquad \qquad -  \int \bigg(c(x,u) + \beta \int {\cal R}(dx'|x,u) \bar{J}_m^n(x') \bigg) \gamma(du|x)  \bigg| \nonumber \\
&=  \max_{\gamma(\cdot|x) \in {\cal P}(\mathbb{U})} \sup_{{\cal R}(\cdot|x,\cdot) \in {\cal D}^n_x} \bigg| \int  \beta \int {\cal R}(dx'|x,u) J_m^n(x') \bigg) \gamma(du|x)   \nonumber \\
& \qquad \qquad \qquad\qquad \qquad \qquad -  \int  \beta \int {\cal R}(dx'|x,u) \bar{J}_m^n(x') \bigg) \gamma(du|x)  \bigg| \nonumber \\
&\leq \beta ||J_m^n - \bar{J}_m^n||_{\infty}.
\end{align}
That is, $||J_{m+1}^n - \bar{J}_{m+1}^n||_\infty \le \beta ||J_m^n -\bar J_m^n||_\infty$. Therefore, the iterations converge to a fixed point $J_\infty^n \in C_b(\mathbb{X})$ and satisfy $\lim_{m\to\infty} ||J_m^n - J_\infty^n||_\infty = 0.$ \qed

\begin{proposition}
    Suppose Assumption (\ref{assumption:weakDRO}) holds. Then, for $J \in C_b(\mathbb{X})$,
    \[
    \min_{\gamma(\cdot|x)\in \P(\mathbb{U})} \sup_{q \in {\cal D}^n_x} g_J(x,\gamma, q) =   \sup_{q \in {\cal D}^n_x} \min_{\gamma(\cdot|x)\in \P(\mathbb{U})} g_J(x,\gamma, q).
    \]
\end{proposition}

\textbf{Proof.} As $g_J$ (\ref{simpRecursion}) is affine in $\gamma$ and $q$, and since $\P(\mathbb{U})$ and ${\cal D}^n_x$ are compact and convex, Sion's minimax theorem \cite{Sion1958} gives the result. \qed

\begin{theorem}\label{thm:weakDROsolution}
Consider (\ref{DiscountedOpt}) and the DRO formulation (\ref{DRODynamicCase_v2}). 
Suppose that Assumption \ref{assumption:weakDRO} holds. Then, $J_\infty^n(x)$ is the DRO value for ${\cal D}^n$:
\[
J_\infty^n(x) = \inf_{\gamma \in \Gamma} \sup_{{\cal R} \in {\cal D}^n} J_\beta (x, {\cal R}, c, \gamma).
\]
\end{theorem}

\textbf{Proof.} For every $x\in \mathbb{X}$, Sion's theorem \cite{Sion1958} and compactness gives a saddle-point $(\gamma^*_n(\cdot|x), q^*_n(x)) \in \P(\mathbb{U}) \times {\cal D}^n_x$ for $g_{J_\infty^n}(x, \cdot, \cdot)$. That is,
\[
g_{J^n_\infty}(x, \gamma^*_n(\cdot|x), q) \le J_\infty^n(x) \le g_{J^n_\infty}(x, \gamma, q^*_n(x))
\]
for every $\gamma \in \P(\mathbb{U})$ and every $q \in {\cal D}^n_x$, and where $g_{J^n_\infty}(x, \gamma^*_n(\cdot|x), q^*_n(x)) = J_\infty^n(x)$. A measurable selection theorem (see \cite[Theorem 4.2, Theorem 4.3]{rieder1979equilibrium}) yields measurable selectors for $x\mapsto \gamma^*_n(\cdot|x)$ and $x\mapsto q_n^*(x)$. We define the glued kernel (where by glueing, we refer to the collection of measures $q_n^*(x)(\cdot|u)$ being merged into a well-defined kernel, and thus in a measurable fashion) ${\cal R}^*_n(\cdot|x,u) := q_n^*(x)(\cdot|u)$. Indeed, ${\cal R}^*_n$ is a measurable stochastic kernel, and thus ${\cal R}^*_n \in {\cal D}^n$. From the saddle-point inequalities, we can establish that $J_\infty^n(x)$ is indeed the DRO value for ${\cal D}^n$. 
\qed

\begin{theorem}\label{thm:weakDROconvergence}
Consider (\ref{DiscountedOpt}) and the DRO formulation (\ref{DRODynamicCase_v2}). 
Suppose that Assumption \ref{assumption:weakDRO} holds. The DRO solution can be obtained via the iterations given by (\ref{StageWiseDPRest}) so that 
\[
\lim_{n \to \infty} \lim_{m \to \infty} J^n_m(x) = J^*_{\beta}(x).
\]
\end{theorem}

\textbf{Proof.} We wish to show that
\[
J_\beta^*(x) = \lim_{n \to \infty} \lim_{m \to \infty} J^n_m(x) =: J^\infty_\infty(x).
\]
To this end, we will show that $|\lim_{n \to \infty} J^n_\infty(x)-J_\beta^*(x) | \to 0$. We have that for every $m \in \mathbb{N}$
\[
|J^n_{\infty}(x) - J_\beta^*(x) | \leq  |J^n_{\infty}(x) - J^n_{m}(x)|  + |J^n_{m}(x)  - J^{\infty}_m(x)| + |J^{\infty}_m(x)  -    J_\beta^*(x)|
\]
where $J^{\infty}_m(x)$ is the value iteration applied for the nominal model.

By an iterated application of convergence with $J^n_0 \equiv 0$ and $J^{\infty}_0 \equiv 0$. By an inductive argument, it follows that for every fixed $m \in \mathbb{N}$, for any $x_n \to x$, 
\[
|J^n_{m}(x_n)  - J^{\infty}_m(x)| \to 0,
\]
as $n \to \infty$, since the equilibrium kernels converge weakly continuously, it follows that
\[
|J^n_{m+1}(x_n)  - J^{\infty}_{m+1}(x)| \to 0,
\]
as well, by an application of a generalized dominated convergence theorem \cite[Theorem 3.5]{serfozo1982convergence} applied to the iterations (\ref{minmaxcontn}).
Accordingly, for any $m$, by induction, we have that $|J^n_{m}(x)  - J^{\infty}_m(x)| \to 0$. 

Furthermore, the first and the third terms above can be made arbitrarily small by taking $m$ large enough. Therefore, for every $\epsilon > 0$, there exists $\bar{m}$ so that  $|J^n_{\infty}(x) - J^n_{m}(x)|\leq \epsilon/3 $ and $ |J^{\infty}_m(x)  -    J^{\infty}(x)| \leq \epsilon/3$ for all $m \geq \bar{m}$ and for this $\bar{m}$ we have that there exists $n$ large enough that $|J^n_{\bar{m}}(x) - J^{\infty}_{\bar{m}}(x)| \leq \epsilon/3$. Therefore, for every $\epsilon > 0$, there exists $N$ such that for all $n \geq N$, $|J^n_{\infty}(x) - J^{\infty}_\infty(x)|\leq \epsilon$. Thus, we have $\lim_{n\to \infty} \lim_{m\to \infty} J_m^n(x) = J_\beta^*(x)$. \qed


\begin{theorem}\label{thm:weakRSPambiguity}
Consider (\ref{DiscountedOpt}) and the DRO formulation (\ref{DRODynamicCase_v2}). 
Suppose that Assumption \ref{assumption:weakDRO} holds. Then, DRO (\ref{DRODynamicCase_v2}), value convergence, and RSP (\ref{RSPDynamicCase}) robustness hold within the ambiguity classes ${\cal D}^n$.
\end{theorem}

\textbf{Proof.}
What is left to show is that value convergence and RSP robustness hold.

Let ${\cal R}_n \in {\cal D}^n$ be a sequence of weakly continuous kernels. It suffices to show that this sequence of kernels converges continuously weakly to $\T$. That is, suppose $(x_n,u_n) \to (x,u)$. The uniform ambiguity constraint gives
\[
\sup_{(x,u) \in \mathbb{X}\times\mathbb{U}} \rho_\F ({\cal R}_n(\cdot|x,u), \T(\cdot| x, u)) \le \frac1n,
\]
Thus, we have that
\begin{align}\label{weakRn}
\rho_\F({\cal R}_n(\cdot|x_n,u_n), \T(\cdot|x,u)) &\le \rho_\F({\cal R}_n(\cdot|x_n,u_n), \T(\cdot|x_n,u_n)) + \rho_\F(\T(\cdot|x_n,u_n), \T(\cdot|x,u)) \nonumber \\
& \le \frac1n + \rho_\F(\T(\cdot|x_n,u_n), \T(\cdot|x,u))
\end{align}
where the last term goes to 0 by the weak continuity of $\T$. By Theorem \ref{fully_weak_suff_cont}, value convergence holds, and by Theorem \ref{robust_fully}, RSP holds. 
\qed

\begin{remark}
It appears that the truly important distinction between RSP and DRO in the above context is the compactness condition of the space of allowable kernels (in the uncertainty set) given in (\ref{statewiseEquiKernels}), which requires an Arzela-Ascoli type equi-continuity condition to allow for an application of a minimax theorem. This is not required for the RSP setting.
\end{remark}

\subsection{Beyond weak convergence: Continuous total variation convergence in actions}
\label{sec:TV_dynamic}

In the results above, we considered metrics $\rho=\rho_\F$ on $\cal P(\mathbb{X})$. 
In this final section, we consider ambiguity sets defined with respect to the total variation metric. More specifically, mirroring \eqref{statewiseEquiKernels} and using the same notation, in this section we put

\begin{align}\label{TVstatewiseEquiKernels}
    {\cal D}^{n}_x := \bigg \{ {\cal R}(\cdot|x,\cdot) \in C(\mathbb{U},\P(\mathbb{X})) : \; &\sup_{u \in \mathbb{U}} ||{\cal R}(\cdot|x,u), \T(\cdot|x,u)||_{TV} \le \frac1n,  \nonumber\\ 
    & u \mapsto {\cal R}(\cdot|x,u) \text{ is uniformly equicontinuous} \bigg \}
\end{align}
and we define the global ambiguity sets as
\begin{align} \label{ambTVGlobal}
    {\cal D}^n := \left\{ {\cal R} : x\mapsto {\cal R}(\cdot|x,\cdot) \text{ is measurable},\quad {\cal R}(\cdot|x,\cdot)\in{\cal D}^n_x \text{ for every }x\in\mathbb{X} \right\}.
\end{align}
As the total variation metric falls under our class of convex metrics (\ref{convexAmbig}), the ambiguity sets defined above are convex. 


\begin{assumption}\label{assumption:TVDRO}
Suppose that $\mathbb{U}$ is compact, $\T$ is continuous in total variation, and, for every $x\in\mathbb{X}$, $u\mapsto\T(\cdot|x,u)$ is total variation continuous in $u$ and ${\cal D}^{n}_x$ is compact under total variation. Let the uncertainty sets be characterized by ${\cal R}\in{\cal D}^n$ as defined in (\ref{ambTVGlobal}), and that $x\mapsto{\cal D}^n_x$ has a measurable graph. 
Suppose further that $c:\mathbb{X}\times\mathbb{U}\to\mathbb{R}$ is bounded and measurable and, for every $x\in\mathbb{X}$, $c(x,\cdot)$ is continuous.
\end{assumption}

\begin{proposition}\label{prop:TVDPwelldefined}
Consider (\ref{DiscountedOpt}) and the DRO formulation (\ref{DRODynamicCase_v2}). 
Suppose that Assumption \ref{assumption:TVDRO} holds. Then, the iteration step defined by (\ref{StageWiseDPRest}) is a well-defined contraction with contraction rate $\beta$ and the iterations converge to a fixed point $J_\infty^n \in B_b(\mathbb{X})$ which satisfies 
\[
\lim_{m\to\infty} ||J_m^n - J_\infty^n||_\infty = 0.
\]
\end{proposition}

\textbf{Proof.} In our case, we can establish for our function $g_J: \mathbb{X}\times \P(\mathbb{U})\times{\cal D}^n_x \ni (x,\gamma,q) \mapsto g_J(x,\gamma,q)\in \mathbb{R}$, measurable in $x$, continuous in $\gamma$ and $q$, $x\mapsto {\cal D}^n_x$ has a measurable graph, and $\P(\mathbb{U})$ and ${\cal D}^n_x$ are both compact, $G(x):=\min_{\gamma \in \P(\mathbb{U})} \max_{q\in{\cal D}^n_x} g_J(x,\gamma, q)$ is measurable; see \cite[Theorem 2]{himmelberg1976optimal}, \cite{Schal}.

The proof differs from that of the weak convergence case in one important respect: since the cost function is not assumed to be continuous in $x$, the iterations need not preserve continuity in $x$. That is, the appropriate space is $B_b(\mathbb{X})$, the space of bounded measurable real-valued functions on $\mathbb{X}$, equipped with the supremum norm.

Note, for $J\in B_b(\mathbb{X})$, we have
\[
\bigg |\int J d\pi_1 - \int J\pi_2 \bigg| = \bigg |\int J (d\pi_1 - d\pi_2) \bigg| \le ||J||_\infty ||\pi_1 - \pi_2||_{TV}.
\]
Therefore, we have that $\pi \mapsto \int Jd\pi$ is continuous under total variation convergence. Furthermore, since $q\in {\cal D}^n_x$ is continuous in total variation in $u$ and $c$ is continuous in $u$, we have that $u \mapsto c(x,u) + \beta\int J(x')q(x'|u)$ is continuous. Thus, $g_J$ (\ref{simpRecursion}) is continuous in $(\gamma, q)$ for each $x\in \mathbb{X}$. By the compactness of $\P(\mathbb{U})$ and ${\cal D}^n_x$, and the measurability of the graph of $x\mapsto {\cal D}^n_x$, we have that for $J_m^n \in B_b(\mathbb{X})$,
\[
J_{m+1}^n(x) = \min_{\gamma(\cdot|x)\in \P(\mathbb{U})} \sup_{q \in {\cal D}^n_x}g_{J_m^n}(x,\gamma, q) \in B_b(\mathbb{X}).
\]

The contraction argument is identical to that in Proposition \ref{prop:weakDPwelldefined}. Therefore, since $||J_{m+1}^n - \bar{J}_{m+1}^n||_\infty \le \beta||J_m^n-\bar{J}_m^n||_\infty$, we have that the iterations converge to a fixed point $J_\infty^n \in B_b(\mathbb{X})$ and satisfy $\lim_{m\to\infty} ||J_m^n-J_\infty^n||_\infty =0$. \qed

\begin{proposition}
    Suppose Assumption \ref{assumption:TVDRO} holds. Then, for $J \in B_b(\mathbb{X})$,
    \[
    \min_{\gamma(\cdot|x) \in \P(\mathbb{U})} \sup_{q \in {\cal D}^n_x} g_J(x,\gamma,q) = \sup_{q \in {\cal D}^n_x} \min_{\gamma(\cdot|x) \in \P(\mathbb{U})}  g_J(x,\gamma,q)
    \]
\end{proposition}

\textbf{Proof.} As $g_J$ (\ref{simpRecursion}) is affine in $\gamma$ and $q$, and since $\P(\mathbb{U})$ and ${\cal D}^n_x$ are compact and convex, Sion's minimax theorem gives the result. \qed

\begin{theorem}
    Consider (\ref{DiscountedOpt}) and the DRO formulation (\ref{DRODynamicCase_v2}). Suppose that Assumption \ref{assumption:TVDRO} holds. Then, $J_\infty^n(x)$ is the DRO value for ${\cal D}^n$:
        \[
    J_\infty^n(x) = \inf_{\gamma\in\Gamma} \sup_{{\cal R}\in{\cal D}^n} J_\beta(x,{\cal R},c,\gamma).
    \]
\end{theorem}
The proof is identical to that of Theorem \ref{thm:weakDROsolution} and we omit it. 
%

\begin{theorem}\label{thm:TVDROconvergence}
Consider (\ref{DiscountedOpt}) and the DRO formulation (\ref{DRODynamicCase_v2}). Suppose that Assumption \ref{assumption:TVDRO} holds. The DRO solution can be obtained via the iterations given by (\ref{StageWiseDPRest}) so that
\[
\lim_{n\to\infty}\lim_{m\to\infty}J_m^n(x) = J_\beta^*(x).
\]
\end{theorem}

\textbf{Proof.} The argument is identical to that in Theorem \ref{thm:weakDROconvergence}.

\begin{theorem}\label{thm:TVRSPambiguity}
    Consider (\ref{DiscountedOpt}) and the DRO formulation (\ref{DRODynamicCase_v2}). Suppose that Assumption \ref{assumption:TVDRO} holds. Then, DRO (\ref{DRODynamicCase}), value convergence, and RSP (\ref{RSPDynamicCase}) robustness hold within the ambiguity classes ${\cal D}^n$.
\end{theorem}

\textbf{Proof.} What is left to show is that value convergence and RSP robustness hold.

Let ${\cal R}_n\in{\cal D}^n$, and let $\gamma_{{\cal R}_n}^*$ be an optimal policy for ${\cal R}_n$. The uniform ambiguity constraint gives
\[
\sup_{(x,u)\in\mathbb{X}\times\mathbb{U}}\left\|{\cal R}_n (\cdot|x,u)- \T (\cdot|x,u) \right\|_{TV} \leq\frac1n.
\]

By \cite[Theorem 2.6]{kara2020robustness}, we have
\[
\left| J_\beta(x, {\cal R}_n, \gamma_{{\cal R}_n}^*) - J_\beta^*(x) \right| \le \frac{||c||_\infty \beta}{(\beta-1)^2} \sup_{(x,u)\in \mathbb{X}\times\mathbb{U}} || {\cal R}_n(\cdot|x,u) - \T(\cdot | x,u) ||_{TV}.
\]

Respectively, by \cite[Theorem 2.5.1]{KaraYuksel2021Chapter}, we have
\[
\left| J_\beta(x,\T,\gamma_{{\cal R}_n}^*) - J_\beta^*(x) \right| \leq \frac{2\|c\|_\infty\beta}{(1-\beta)^2} \sup_{(x,u)\in\mathbb{X}\times\mathbb{U}} \left\|{\cal R}_n(\cdot|x,u)-\T(\cdot|x,u)\right\|_{TV}.
\]
Thus,
\[
\left| J_\beta(x, {\cal R}_n, \gamma_{{\cal R}_n}^*) - J_\beta^*(x) \right| \to 0, \qquad \text{and} \qquad \left| J_\beta(x,\T,c,\gamma_{{\cal R}_n}^*) - J_\beta^*(x) \right| \to 0.
\]
That is, both value convergence and RSP robustness hold.
\qed

\section{Reflection and Conclusion}

In our paper we revisited the mathematically interesting and practically highly relevant problem of robustness under two commonly studied perspectives and formulations. Notably, we showed that these two formulations, referred to as DRO \& RSP in our paper, are not asymptotically equivalent, and we established relationship properties including conditions under which these formulations do imply one another. During our analysis, some further observations have been made:

\begin{itemize}
\item DRO provides a minimax approach, provides uniform guarantees across a variety of models, and is thus a natural general formulation.
\item Since DRO is based on a game theoretic formulation, a perhaps natural conjecture that asymptotic DRO robustness would in general imply RSP robustness is not correct.
\item On the other hand, DRO may be a demanding concept: (i) DRO demands a metric space structure on the space of models, which RSP does not (such as setwise convergence being allowed under RSP). (ii) The dynamic formulation of DRO can be ambigious as various and somewhat inconsistent formulations (e.g. with regard to the leader follower formulation which is global versus stage-wise) in the literature highlight. (iii) Furthermore, the well-posedness of a dynamic programming based formulation of DRO requires more stringent conditions leading to measurable selection and regularity, when compared with RSP robustness.
\item RSP is much more common in applied mathematics and general natural and applied sciences: One could argue that model based thinking and technical design perhaps implicitly assumes RSP robustness.
\item As our paper has shown, however, the particular convergence notion to an ideal model may be critical as it affects the regularity of the optimized closed-loop path of approximate models together with their controls, the regularity of which impacts the overall value convergence and RSP robustness properties.
\end{itemize}

\appendix
\section{Dynamic Counterexamples to Equivalence}

We present two examples to highlight that, in general, there are no implication relationships between the two robustness formulations in the multi-stage dynamic setting in general. Take together, these prove Theorem \ref{DynamicNotEquiv}. Both examples follow directly from the single-stage setup developed in Section \ref{sec:static_examples}. 

\begin{example}

In the following, we will show that robustness in the sense of RSP does not imply robustness in the sense of DRO. Let the state space be $\mathbb{X} = \mathbb{R}^2$, where the state at time $t$ is given by $X_t := (R_t, Z_t)$. Let $\mathbb{U} = \mathbb{R}$ denote the action space.

Let for $x_t \in \mathbb{R}^2$, $Q(dy_t|x_t) = \mathrm{Unif}([-1, 1])$, so that $Q$ is a non-informative channel.

Let the stage-wise cost function be given as:
\[
c(X_t, U_t) = R_t^2 e^{R_t^2} (Z_t - U_t)^2
\]

We let $\T_n$ be defined such that $X_{t+1}$ evolves independently of the action $U_t$ as follows:

\begin{align}
R_{t+1} & \sim (1-\frac{1}{n})\delta_0 + \frac{1}{n}\mathcal{N}(0,1) \nonumber \\
Z_{t+1} & \sim \delta_{\frac{1}{n}} \nonumber
\end{align}

where $\mathcal{N}(0,1) $ is a standard Gaussian with mean 0 and unit variance. We let $P=\delta_{(0,0)}$. As $n\rightarrow \infty$, it is clear that $ \T_n \rightarrow \T$ weakly, where the transition kernel $\T$ is $\delta_{(0,0)}$.
Thus, we have the following cost criterion:
\[
J_\beta (P, \T_n, \gamma) = E_{P}^{\T_n, \gamma} [\sum\limits_{t=0}^\infty \beta^t R_t^2 e^{R_t^2} (Z_t - U_t)^2]
\]

Under $\T_n$, the optimal policy $\gamma_{\T_n}^*(Y_t) = \frac{1}{n}$ for all $t \in \mathbb{Z}_+$, since $Z_t = \frac{1}{n}$, almost surely. Thus, we have the following.
\[
J_\beta (P, \T_n, \gamma_{\T_n}^*) = E_{P}^{\T_n, \gamma_{\T_n}^*} [\sum\limits_{t=0}^\infty \beta^t R_t^2 e^{R_t^2} (0)^2] = 0
\]

If we then apply this constructed policy $\gamma_{\T_n}^*$ to the true model $\T$, the cost is:
\[
J_\beta (P, \T, \gamma_{\T_n}^*) = E_{P}^{\T, \gamma_{\T_n}^*} [\sum\limits_{t=0}^\infty \beta^t (0)^2 e^{(0)^2} (0 - \frac{1}{n})^2] = 0
\]

Since the optimal cost for the true model is $J_\beta^*(P, \T) = 0$, we have that
\[
\lim_{n\rightarrow \infty} \bigg| J_\beta(P, \T, \gamma_{\T_n}^*) - J_\beta^*(P, \T)  \bigg| = 0
\]

Under DRO, however; for $n \in \mathbb{N}$ we have that the ambiguity set contains adversarial kernels $\bar{\T}$ where $Z_t$ is no longer a deterministic constant. Because $Q$ is non-informative, any policy $\gamma \in \Gamma$ either outputs a deterministic value for $U_t$, or a randomized output that is uninformative about the state. Thus, we have that $(Z_t-U_t)^2 >0$ on a set of positive measure. Since $R_t^2e^{R_t^2}$ is not integrable, the expectation diverges for any $\gamma \in \Gamma$. Therefore, for all $n \in \mathbb{N}$, we have
\[
\inf_{\gamma \in \Gamma} \sup_{\rho(\bar{\T},\T) \le \frac{1}{n}} J_\beta(P, \bar{\T}, \gamma) = \infty
\]
\label{DDROfails}
\end{example}

\begin{example}\label{DRSPfails}
In the following, we will show that robustness in the sense of DRO does not imply robustness in the sense of RSP.

Let $\beta \in (0,1)$ be fixed. Let $\mathbb{U} = [0,1]$ denote the action space and $\mathbb{X} = \{-1,0\} \cup \{1/n : n \in \mathbb{N}\}$ denote the state space. Let for $x_t \in \mathbb{X}$, $Q(dy_t|x_t) = \mathrm{Unif}([-1,1])$, so that $Q$ is a non-informative channel.

Let $P = \delta_{-1}$ be fixed. Define the nominal transition kernel $\T$ by $\T(\cdot|x,u) = \delta_0$ for every $(x,u)\in\mathbb{X}\times\mathbb{U}$, and for $n\in\mathbb{N}$ define the perturbed transition kernel $\T_n$ by $\T_n(\cdot|x,u) = \delta_{1/n}$. Endow $\mathcal{P}(\mathbb X)$ with any metric $\rho$ which metrizes weak convergence and define
\[
    \rho_\infty(\T_1,\T_2) = \sup_{(x,u)\in\mathbb X\times\mathbb U} \rho\big(\T_1(\cdot|x,u),\T_2(\cdot|x,u)\big).
\]
Since $\delta_{1/n}\to\delta_0$ weakly, we have $\rho_\infty(\T_n,\T) = \rho(\delta_{1/n},\delta_0) \to 0$. Let the stage-wise cost function $c:\mathbb X\times\mathbb U\to\mathbb R_+$ be given by
\[
    c(-1,u)=0, \qquad c(0,u)=u^2
\]
and, for $n\in\mathbb N$,
\[
    c(\frac{1}{n},u)=\frac1n(1-u)^2.
\]

Under the perturbed model $(P,\T_n)$, we have $X_0=-1$ and $X_t=1/n$ for every $t\ge1$. Thus, the stationary policy $\gamma^*_{\T_n}(Y_{[0,t]},U_{[0,t-1]})=1$ for every $t\ge0$ is optimal, and $J_\beta^*(P,\T_n) = J_\beta(P,\T_n,\gamma^*_{\T_n}) = 0$.
For the true model $(P,\T)$, the policy taking $U_t=0$ for every $t\ge0$ has zero cost, and hence $J_\beta^*(P,\T)=0$. However, when applying the optimal policy of the perturbed model to the true model, we have $X_0=-1$ and $X_t=0$ for every $t\ge1$. Therefore,

\begin{align}
    J_\beta(P,\T,\gamma^*_{\T_n}) =E_P^{\T,\gamma^*_{\T_n}} \bigg[ \sum_{t=0}^\infty \beta^t c(X_t,U_t) \bigg] =\sum_{t=1}^\infty \beta^t = \frac{\beta}{1-\beta} \ne 0. \nonumber
\end{align}

Thus, robustness in the sense of RSP does not hold. That is,
\[
    J_\beta(P,\T,\gamma^*_{\T_n}) \not\to J_\beta^*(P,\T).
\]

We now show that the DRO criterion holds. We must show that
\[
    \inf_{\gamma\in\Gamma} \sup_{\bar{\T}:\rho_\infty(\bar{\T},\T)\le r} J_\beta(P,\bar{\T},\gamma) \to 0 = J_\beta^*(P,\T).
\]
We obtain an upper bound by choosing the admissible policy $\gamma_t(Y_{[0,t]},U_{[0,t-1]})=0$ for $t\ge0$. Let $g(x)=c(x,0)$, so that
\[
    g(-1)=g(0)=0, \qquad g(1/n)=\frac1n,
\]
and hence $g\in C_b(\mathbb X)$. Since $\rho$ metrizes weak convergence and $g\in C_b(\mathbb X)$, we have
\[
    \sup_{\mu:\rho(\mu,\delta_0)\le r}\int g(x)\mu(dx)\to0
\]
as $r\to0$. For every $\bar{\T}$ such that $\rho_\infty(\bar{\T},\T)\le r$, we have $\rho\big(\bar{\T}(\cdot|x,u),\delta_0\big)\le r$ for every $(x,u)\in\mathbb X\times\mathbb U$. Thus, under the policy $U_t=0$,
\[
    E_P^{\bar{\T},0}[g(X_t)] \le \sup_{\mu:\rho(\mu,\delta_0)\le r}\int g(x)\mu(dx)
\]
for every $t\ge1$. Therefore,

\begin{align}
    0 &\le \inf_{\gamma\in\Gamma} \sup_{\bar{\T}:\rho_\infty(\bar{\T},\T)\le r} J_\beta(P,\bar{\T},\gamma) \le \sup_{\bar{\T}:\rho_\infty(\bar{\T},\T)\le r} J_\beta(P,\bar{\T},0) \nonumber\\
    &\le \sum_{t=1}^\infty \beta^t\sup_{\mu:\rho(\mu,\delta_0)\le r}\int g(x)\mu(dx) = \frac{\beta}{1-\beta}\sup_{\mu:\rho(\mu,\delta_0)\le r}\int g(x)\mu(dx) \to0. \nonumber
\end{align}

Therefore, we have that
\[
    \inf_{\gamma\in\Gamma} \sup_{\bar{\T}:\rho_\infty(\bar{\T},\T)\le r} J_\beta(P,\bar{\T},\gamma) \to J_\beta^*(P,\T),
\]
that is,
\[
    \lim_{n\to\infty} \bigg| \inf_{\gamma\in\Gamma} \sup_{\bar{\T}:\rho_\infty(\bar{\T},\T)\le 1/n} J_\beta(P,\bar{\T},\gamma) - J_\beta^*(P,\T) \bigg| = 0.
\]
Thus, robustness in the sense of DRO holds while robustness in the sense of RSP does not.
\end{example}

\end{document}